\documentclass[12pt]{article}

\usepackage[english]{babel}
\usepackage{upref,amsfonts,amsxtra,latexsym,color}
\usepackage{amssymb,amsmath,amsthm,a4wide,epsf,mathrsfs,verbatim,hyperref}
\usepackage[all]{xy}

\newtheorem{theorem}{Theorem}[section]
\newtheorem{lemma}[theorem]{Lemma}
\newtheorem{corollary}[theorem]{Corollary}
\newtheorem{proposition}[theorem]{Proposition}

\theoremstyle{definition}
\newtheorem{definition}[theorem]{Definition}
\newtheorem{remark}[theorem]{Remark}
\newtheorem{example}[theorem]{Example}
\newtheorem{question}[theorem]{Question}

\numberwithin{equation}{section}
\numberwithin{theorem}{section}

\newcommand{\sbo}{\precsim}

\newcommand{\Id}{\mathrm{id}}

\newcommand{\Hom}{\mathrm{Hom}}
\newcommand{\Tr}{\mathrm{Tr}}

\newcommand{\Gr}{\mathrm{Gr}}

\newcommand{\lne}{\lneqq}

\newcommand{\imp}{\Rightarrow}

\newcommand{\cM}{{\cal M}}
\newcommand{\ep}{{\varepsilon}}
\newcommand{\cN}{{\cal N}} 
\newcommand{\cA}{{\cal A}}

\newcommand{\cP}{{\cal P}}
\newcommand{\cS}{{\cal S}}
\newcommand{\cB}{{\cal B}}

\newcommand{\cO}{{\cal O}}
\newcommand{\cH}{{\cal H}}

\newcommand{\cC}{{\mathcal C}}

\newcommand{\cD}{{\mathcal D}}
\newcommand{\C}{{\mathbb C}}
\newcommand{\Z}{{\mathbb Z}}
\newcommand{\N}{{\mathbb N}}

\newcommand{\CP}{{\mathbb{CP}}}

\newcommand{\bL}{{\mathbb L}}
\newcommand{\cK}{{\cal K}}

\newcommand{\R}{{\mathbb R}}
\newcommand{\Cs}{{$C^*$-al\-ge\-bra}}

\newcommand{\nprecsim}{{\operatorname{\hskip3pt \precsim\hskip-9pt |\hskip6pt}}}

\title{On the OpenAI resolution of the quasitrace problem for $C^*$-algebras}

\author{Bruce Blackadar and Mikael R\o rdam\footnote{The second named author was supported by a research grant from the Danish Council for Independent Research, Natural Sciences. Part of this work was done while the second named author was a visitor at Institute Henri Poincar\'e (UAR 839 CNRS--Sorbonne Universit\'e).}}

\begin{document} 

\maketitle

\begin{abstract}
\noindent We give a presentation of the OpenAI proof of the existence of a quasitrace on a \Cs{} that is not a trace, and hence a negative answer to the question, usually credited to Kaplansky, whether an $AW^*$-factor of type II$_1$ must be a $W^*$-algebra.
\end{abstract}



\section{Background and main result}

\subsection{Traces and Quasitraces}

\noindent When we in this section talk about traces and quasitraces on \Cs s, we shall throughout for convenience confine ourselves to unital \Cs s, but several of the mentioned results are also valid for non-unital \Cs s. 

\begin{definition}A {\em trace} on a unital \Cs{} $\cA$ is a nonzero linear functional $\tau \colon \cA\to\C$ satisfying
$$\tau(x^*x)=\tau(xx^*)\geq0$$
for all $x\in \cA$.  The trace is {\em normalized} (a {\em tracial state}) if $\tau(1_\cA)=1$.
\end{definition}

\noindent There is a curious generalization:

\begin{definition}
A {\em 1-quasitrace} on a \Cs{} $\cA$ is a nonzero function $\tau \colon \cA\to\C$ satisfying
\begin{enumerate}
\item[(i)]  $\tau(x^*x)=\tau(xx^*)\geq0$, for all $x\in \cA$. 
\item[(ii)]  $\tau(a+ib)=\tau(a)+i\tau(b)$, for all self-adjoint $a,b\in \cA$.
\item[(iii)]  $\tau$ is linear on all commutative sub-\Cs s of $\cA$.
\end{enumerate}
If there is a 1-quasitrace $\tau_2$ on $M_2(\cA)$ with $\tau_2(\mathrm{diag}(x,0))=\tau(x)$ for all $x\in \cA$, then $\tau$ is called a {\em 2-quasitrace} on $\cA$.  A 2-quasitrace will just be called a {\em quasitrace}.
A quasitrace $\tau$ is {\em normalized} if $\tau(1_\cA)=1$.
\end{definition}

\noindent A positive scalar multiple of a quasitrace is a quasitrace, so any quasitrace can be normalized.
We usually work with normalized quasitraces, but since we sometimes need to extend to matrix algebras we do not assume all quasitraces are normalized.

Not every 1-quasitrace is a quasitrace, see \cite{Kir:1-quasitrace}.  However, for any 1-quasitrace $\tau$ on a 
\Cs{} $\cA$ there is a quasitrace $\tilde\tau$ on $A$ agreeing with $\tau$ on a nonzero
hereditary sub-\Cs{} of $\cA$, \cite{BlaHan:quasitrace}.  A quasitrace on $\cA$ extends uniquely to 
all matrix algebras over $\cA$, \cite[II.4.1]{BlaHan:quasitrace}.

Every trace is a quasitrace.  The converse is the subject of this paper.

The importance of quasitraces is their relation to dimension functions.  The definition uses
a preordering from \cite{Cuntz:dimension}: if $x,y\in \cA$, then $x\sbo y$ (in $\cA$) if there are sequences
$(z_n)$, $(w_n)$ in $\cA$ with $z_nyw_n\to x$ in norm.  This extends the usual preorder
on projections, and roughly says that the ``support''
of $x$ is ``smaller'' than the ``support'' of $y$. The comparison of elements in a \Cs{} is stated here in the original formulation introduced by Cuntz. It has been refined considerably to the so-called Cuntz semigroup, 
$\mathrm{Cu}(\cA)$, which plays an important role in the classification of \Cs s.

\begin{definition}
Let $\cA$ be a \Cs.  A {\em dimension function} on $\cA$ is a nonzero function $D\colon \cA\to[0,\infty)$
such that:
\begin{enumerate}
\item  If $x\sbo y$, then $D(x)\leq D(y)$,
\item  if $x\perp y$ (i.e., $xy=yx=x^*y=yx^*=0$), then $D(x+y)=D(x)+D(y)$,
\end{enumerate}
and such that $D$ extends to all matrix algebras over $\cA$ with the same properties.
If $D(1_\cA)=1$, then $D$ is said to be {\em normalized}.
\end{definition}

\noindent A dimension function automatically has the following properties, cf.\ \cite{BlaHan:quasitrace}:
\begin{enumerate}
\item[(iii)]  $D(x)=D(x^*x)=D(xx^*)=D(x^*)=D(\lambda x)$, for all $x\in \cA$, $\lambda\neq0$.
\item[(iv)]  If $0\leq a\leq b$, then $D(a)\leq D(b)$.
\item[(v)]  $D(x+y)\leq D(x)+D(y)$ and $D(xy)\leq\max(D(x),D(y))$, for all $x,y\in \cA$.
\end{enumerate}
A dimension function is a numerical measure of the ``size (width) of the support'' of an element in a \Cs,
and not its ``height'' or ``location''.

A dimension function need not be (norm-)lower semicontinuous.  But if $D$ is any dimension
function on $\cA$, there is a canonical lower semicontinuous dimension function $D'\leq D$ which agrees
with $D$ on all projections of $\cA$, and in particular $D'(1_\cA)=D(1_\cA)$, 
\cite[V.2.1.18]{BlackadarOperator}.

\begin{example} (cf.\ \cite[II.6.8.14]{BlackadarOperator}.)
Let $X$ be a compact Hausdorff space.  A dimension function $D$ on $C(X)$ corresponds to a
finitely additive Borel measure $\mu$ via $D(f)=\mu({\mathrm{supp}}(f))$, for $f \in C(X)$. The dimension function $D$ is lower semicontinuous
if and only if $\mu$ is countably additive, i.e., a Radon measure.  Radon measures correspond to positive
linear functionals, and hence traces, on $C(X)$ by the Riesz Representation Theorem.  If $\tau$ is a trace
on $C(X)$, then the corresponding dimension function is defined by
$D(f)=\sup_n\tau(f^{1/n})$, for functions $f \in C(X)$, $0\leq f\leq 1$.
\end{example}

\noindent The example above has a non-commutative generalization,  cf.\ \cite{BlaHan:quasitrace}, \cite[II.6.8.13-II.6.8.14]{BlackadarOperator}:

\begin{proposition}
Let $\cA$ be a (unital) \Cs.  There is a natural one-one correspondence between the
quasitraces and the lower semicontinuous dimension functions on $\cA$.
\end{proposition}

\noindent
Results of \cite{Cuntz:dimension} and \cite{BlaRor:extending} show that the quasitraces almost completely
determine (up to equivalence and perforation) the order structure of $\cA$.

There is no (known) analogous clean characterization of traces (unless all quasitraces are traces,
cf.\ Theorem~\ref{HaagerupExact}), so quasitraces, and not traces, are the natural objects to use when studying comparison properties of \Cs s.

The set $QT(\cA)$ of normalized quasitraces on $\cA$, if nonempty, is a Choquet simplex, which is metrizable if
$\cA$ is separable, and the space $T(\cA)$ of tracial states on $\cA$ is (if nonempty) a closed face of $QT(\cA)$  \cite[II.4.4-II.4.5]{BlaHan:quasitrace}.

\subsection{Quasitraces and Finiteness}

\noindent
Recall the definitions of equivalence and subequivalence of projections, and of finite, stably finite,
infinite, and properly infinite projections and \Cs s, e.g., from \cite{BlackadarOperator}. We do remind the reader that a projection $p$ in a \Cs{} $\cA$ is properly infinite if there exist partial isometries $s_1$ and $s_2$ in $\cA$ such that $p = s_1^*s_1 = s_2^*s_2 \ge s_1s_1^*+s_2s_2^*$; and 
$\cA$ is properly infinite if its unit $1_\cA$ is properly infinite.  We shall use the following characterization of properly infinite projections and \Cs s, see e.g.\ \cite[Corollary 3.15]{KirRor:pi}:

\begin{lemma} \label{lm:propinf} A unital \Cs{} is properly infinite if and only if all its non-zero quotients are infinite. A projection in a \Cs{} is properly infinite if and only if it is infinite or zero in any quotient of the \Cs.
\end{lemma}

\noindent
If $p$ and $q$ are projections in $\cA$ and $\tau$ is a quasitrace on $\cA$, then:
\begin{enumerate}
\item[(i)]  If $p\sim q$, then $\tau(p)=\tau(q)$.
\item[(ii)]  If $p\leq q$, then $p$ and $q$ commute, so 
$\tau(q)=\tau(p)+\tau(q-p)$.
\item[(iii)]  If $p\sbo q$, then $\tau(p)\leq\tau(q)$.
\item[(iv)]  If $p\leq q$ and $p\sim q$, then $\tau(q-p)=0$.
\end{enumerate}
In particular, if $\cA$ has a separating family of quasitraces, then $\cA$ is stably finite. In fact, we have:

\begin{theorem}[\cite{Cuntz:dimension}, \cite{BlaHan:quasitrace}, \cite{BlaRor:extending}]   
\label{QTexistThm}
Let $\cA$ be a (unital) C*-algebra.  The following are equivalent:
\begin{enumerate}
\item  $\cA$ admits a quasitrace.
\item  $\cA$ has a stably finite quotient.
\item  No matrix algebra over $\cA$ is properly infinite.
\item The subsemigroup of $V(\cA)$ generated by $[1_\cA]$ is order-isomorphic to $\N$.
\end{enumerate}
\end{theorem}

\noindent Property (iii) is referred to by saying that $\cA$ is not stably properly infinite. The semigroup
$V(\cA)$ in (iv) is the additive semigroup of (Murray--von Neumann) equivalence classes of projections in the stabilization of $\cA$. Property (iv) states that whenever $n[1_\cA] \le m [1_\cA]$ in $V(\cA)$, for some $n,m \in \N$, then  $n \le m$. We outline the proof of the theorem:

\begin{proof}
(i) $\imp$ (ii). A quotient of $\cA$ embeds into a finite $AW^*$-algebra by \cite{BlaHan:quasitrace}, which is stably finite. (ii) $\imp$ (iii).  Any quotient of a properly infinite \Cs{} is properly infinite.  

(iii) $\imp$ (iv). Suppose that $n[1_\cA] \le m [1_\cA]$ in $V(\cA)$ for some $n > m$.  Then $k[1_\cA] \le m [1_\cA]$, for all $k \ge m$. In particular, $2m[1_\cA] \le m[1_\cA]$, which implies that $M_m(\cA)$ is properly infinite.  

(iv) $\imp$ (i). If (iv) holds, then there is a state on the subsemigroup $\N [1_\cA]$ of $V(\cA)$ (mapping $n[1_\cA]$ to $n$), which extends to a state on $V(\cA)$, which further extends to the Cuntz semigroup $\mathrm{Cu}(\cA)$ of $\cA$ by \cite{BlaRor:extending}. This state 
comes from a quasitrace on $\cA$ by \cite{Cuntz:dimension} and \cite{BlaHan:quasitrace}.
\end{proof}

\noindent
See \cite{BlackadarC} for a direct proof of (ii) $\imp$ (i).  In particular, if $\cA$ is simple, then
$\cA$ admits a quasitrace (which is necessarily faithful) if and only if it is stably finite.
 
\subsection{AW*-Algebras} \label{subsec:AW}

\noindent
A {\em $W^*$-algebra} is a \Cs{}  isomorphic to a von Neumann algebra, a weakly closed
unital $^*$-subalgebra of $B(H)$ for a Hilbert space $H$. (Caution: in some
references, ``$W^*$-algebra'' means ``von Neumann algebra''.)

In \cite{Kap:AW*-1951}, Kaplansky defined an apparently reasonable algebraic version of $W^*$-algebras:

\begin{definition}
An {\em $AW^*$-algebra} is a (unital) \Cs{} $\cM$ such that
\begin{enumerate}
\item  Every maximal commutative sub-\Cs{} of $\cM$ is generated by projections.
\item The projections in $\cM$ form a complete lattice.
\end{enumerate}
An $AW^*$-algebra is an {\em $AW^*$-factor} if its center consists only of scalar multiples of the unit.
\end{definition}

\noindent
There are various other characterizations of $W^*$- and $AW^*$-algebras; see e.g., \cite{BlackadarOperator}
and \cite{Berberian}.  $AW^*$-algebras have lots of projections: every self-adjoint element has
Borel spectral projections, and in particular a support projection.

A $W^*$-algebra is an $AW^*$-algebra.  There are commutative $AW^*$-algebras which are not 
$W^*$-algebras \cite[III.1.8.3]{BlackadarOperator}.
There is a type classification for $AW^*$-algebras extending the one for $W^*$-algebras; in particular,
$AW^*$-factors divide into types I, II$_1$, II$_\infty$, and III.  All type I $AW^*$-factors are $W^*$-factors, and there are wild (non-$W^*$) type III $AW^*$-factors.  The critical case is II$_1$:

\begin{question}\label{AWQuestion}
Is every type II$_1$ $AW^*$-factor a $W^*$-algebra?
\end{question}

\noindent
This question (or conjecture) is generally attributed to Kaplansky in the literature, although it never
explicitly appears in this form in his publications; the only published version is the statement in
\cite{Kap:AW*-1968} that ``it is a standing conjecture that an $AW^*$-algebra is $W^*$ if its 
center is $W^*$." This conjucture was shortly disproved in the type III case.  

Moreover, in the first Murray--von Neumann \emph{Rings of Operators}
paper, \cite{MurrayvN} from 1936, the following theorem, which is mostly 
a special case of Theorem~\ref{QTexistThm}, was essentially proved (here written in modern language;
neither the term $AW^*$-algebra nor quasitrace had yet been coined):

\begin{theorem}\label{MvNThm}
Let $\cM$ be a type II$_1$ $AW^*$-factor.  Then there is a unique normalized dimension function $
D$ on $\cM$
with unique corresponding normalized quasitrace $\tau$.  These have the following properties:
\begin{enumerate}
\item If $a\in \cM^+$ and $p$ is its support projection, then $D(a)=D(p)=\tau(p)$.  In particular,
if $q$ is a projection in $\cM$, then $D(q)=\tau(q)$.
\item  $D$ and $\tau$ are faithful, i.e., if $a\in \cM^+$ and $D(a)$ or $\tau(a)$ is zero, then $a=0$.
\item If $p$ and $q$ are projections in $\cM$, then $p\sbo q$ if and only if $D(p)\leq D(q)$,
i.e., $\tau(p)\leq\tau(q)$.
\item  $D$ is lower semicontinuous, and countably additive on projections; $\tau$ is normal.
\end{enumerate}
\end{theorem}

\noindent
There were a few lemmas in  \cite[Section 6]{MurrayvN} which do not apply verbatim to $AW^*$-factors.
The principal one is Lemma~6.1.2 ($\sigma$-additivity of equivalence of projections).  This was adapted to
$AW^*$-algebras in \cite{Kap:AW*-1951}, cf.\ \cite{Kap:AW*-1968}, \cite{Berberian}.  There is also an alternate $AW^*$-proof of the main consequence used in the proof of Theorem~\ref{MvNThm} (Lemma 6.2.3, total comparability of projections) \cite[\S14, Corollary 1]{Berberian} (Lemma 6.1.3 also uses Lemma~ 6.1.2,
but has a lattice-theoretic proof \cite[\S1, Theorem 1]{Berberian}).
Lemma 6.2.1 (the left and right projections of any element are equivalent) also does not work verbatim.  This was also adapted to
$AW^*$-algebras in \cite{Kap:AW*-1951}, cf.\ \cite{Kap:AW*-1968}, \cite[\S20, Theorem 3]{Berberian}.
(It is essentially just a consequence of polar decomposition, which holds in $AW^*$-algebras.)
Lemma 6.2.1 is only used in the proof of Lemma 6.2.2, which is needed for the alternate proof but has an elementary proof in any simple \Cs{} with real rank 0 ((SP) suffices; cf.\ \cite[II.5.4.5, III.5.2.16]{BlackadarOperator}, \cite[\S14, Proposition 3]{Berberian}).  

Murray and von Neumann also did not address the question of extendability to matrix algebras; 
this is nearly trivial for 
$W^*$-algebras since a matrix algebra over a $W^*$-algebra is a $W^*$-algebra.  A matrix algebra over
an $AW^*$-algebra is also an $AW^*$-algebra, but this is quite nontrivial in the II$_1$ case, cf.\ \cite{Berberian}.

Murray and von Neumann asked (\S15.4, Problem 11) if the quasitrace was necessarily a trace, i.e.,  linear.  
If it were, then by normality the GNS representation from the trace would exhibit $\cM$ as a von Neumann algebra (see \cite{Wright80} for a better result).  Conversely, it was proved in \cite{MurrayvN2} by a spatial argument that if 
$\cM$ is a $W^*$-algebra, then the quasitrace is a trace.  Thus the Murray--von Neumann question is equivalent to Question \ref{AWQuestion}.

In \cite{BlaHan:quasitrace}, a GNS-type construction using ultraproducts was given showing that any
quasitrace on a \Cs{} can be extended to an enveloping $AW^*$-algebra (an $AW^*$-factor if
the quasitrace is extremal).  Thus Question~\ref{AWQuestion} is equivalent to:

\begin{question}\label{QuasiQues}
Is every quasitrace on a \Cs{} a trace?
\end{question}

\noindent
Since nonlinearity of a quasitrace is realizable on a two-element subset, it suffices to ask whether
every quasitrace on a {\em separable} \Cs{} is a trace.

The main result of this paper is a construction yielding a counterexample to this question, providing also a counterexample
to Question \ref{AWQuestion}.

\subsection{Survey of Known Results}

\noindent
The following properties of quasitraces were shown in  \cite{BlaHan:quasitrace}:

\begin{proposition}
Let $\tau$ be a normalized quasitrace on a unital \Cs{} $\cA$.  Then:
\begin{enumerate}
\item  $\tau$ is order-preserving: if $0\leq a\leq b$, then $\tau(a)\leq\tau(b)$.
\item  If $a,b\in \cA^+$, then $\tau(a+b)\leq 2(\tau(a)+\tau(b))$.  By a similar argument
using roots of unity, if $a_1,\dots,a_n\in \cA^+$, then $\tau\left ( \sum_{k=1}^n a_k\right ) \leq n\sum_{k=1}^n\tau(a_k)$.
\item If $x,y\in \cA$, then  $|\tau(x)-\tau(y)|\leq\sqrt{2} \, \|x-y\|$.  In particular, $\tau$ is continuous.
\item  The set $\mathcal{J}=\{x\in \cA\ |\ \tau(x^*x)=0\}$ is a closed ideal of $\cA$, and $\tau$ descends to a
faithful quasitrace on $\cA/\mathcal{J}$.
\end{enumerate}
\end{proposition}

\noindent
In \cite{Haa:quasitraces}, Haagerup obtained the following characterization (see \cite{CuntzPed-JFA} for an
earlier related result), with condition (iii) added by Pop \cite{Pop:traces}. The tensor product in (iv) is the minimal tensor product, and $C^*_\lambda(\mathbb{F}_\infty)$ is the reduced group \Cs{} of the free group on infinitely many generators.

\begin{theorem}
[Haagerup, Pop] \label{thm:HP} 
The following conditions are equivalent for each unital \Cs{} $\cA$:
\begin{enumerate}
\item $\cA$ admits no tracial state,
\item there exist $0 < \delta < 1$, $n \ge 2$, and $x_1, \dots, x_n \in \cA$ satisfying
\begin{equation} \label{eq:UH}
\sum_{j=1}^n x_j^*x_j = 1_\cA, \qquad \sum_{j=1}^n x_jx_j^*  \le \delta \cdot 1_\cA,
\end{equation}
\item there exists $n \ge 1$ such that each $a \in \cA$ is a sum of $n$ commutators from $\cA$,
\item $\cA \otimes C^*_\lambda(\mathbb{F}_\infty)$ is properly infinite.
\end{enumerate}
\end{theorem}

\noindent 
Haagerup, \cite{Haa:quasitraces}, then used this to obtain the best known result about linearity of quasitraces (see 
\cite{HaaTho:traces} for an alternate proof using random matrices, and \cite{BrownWQuasitraces} for a simple
proof in the finite nuclear dimension case). Haagerup proved the result in the unital case, and it was extended by Kirchberg, \cite{Kir:quasitraces}, to the general non-unital case. A new proof using selflessness was recently obtained by
Gould and Robert, \cite{Gould-Robert}. 

\begin{theorem}\label{HaagerupExact}
Every quasitrace on an exact \Cs{} is a trace.
\end{theorem}

\noindent 
We note that if \eqref{eq:UH} holds for some $(n,\delta)$, then $\delta \ge 1/n$ (because it forces $\|x_i\|^2 \le \delta$ for all $i$.) Conversely, if $n \ge 1/\delta$, then we can realize \eqref{eq:UH} in any properly infinite \Cs{} $\cA$ by taking isometries $s_1, \dots, s_n \in \cA$ with orthogonal range projections and set $x_i = n^{-1/2} s_i$, for $1 \le i\le n$. If \eqref{eq:UH} holds with $\delta = 1/n$, then $x_i$ necessarily arises in this way.

It is convenient to formalize \eqref{eq:UH} as follows.  An element $x$ in a \Cs{} $\cA$ is
{\em hyponormal} if $xx^*\leq x^*x$ and $xx^*\neq x^*x$.  (There is inconsistency in the literature
whether normal elements are considered hyponormal; we will not in order to avoid constantly
saying ``nonnormal.'')

\begin{definition} \label{def:n-delta-comp}
Let $\cA$ be a (unital) \Cs{}.
\begin{enumerate}
\item  An $n$-tuple $\{x_1,\dots,x_n\}$ of elements of $\cA$ is {\em $n$-hyponormal} if
$$\sum_{k=1}^nx_kx_k^*\lne\sum_{k=1}^nx_k^*x_k\ .$$
\item  Let $n \ge 2$ and $1/n \le \delta<1$.  An $n$-tuple $\{x_1,\dots,x_n\}$ of elements of $\cA$ is 
{\em $(n,\delta)$-hyponormal} if
$$\sum_{k=1}^n x_k^*x_k=1_\cA, \qquad \sum_{k=1}^nx_kx_k^*\leq\delta\cdot1_\cA.$$
\item  The \Cs{} $\cA$ is {\em $n$-hyponormal}, respectively, {\em $(n,\delta)$-hyponormal}, if it contains an
$n$-hyponormal, respectively, an $(n,\delta)$-hyponormal, set.
\item  Let $p,q \in \cA$ be projections. Let $n \ge 1$ and $0 < \delta \le 1$. Write $p \precsim_{\, n,\delta} q$ if there exist $x_1, \dots, x_n \in \cA$ such that $\sum_{i=1}^n x_i^*x_i=p$ and $\sum_{i=1}^n x_ix_i^* \le \delta \cdot q$.
\end{enumerate}
\end{definition}

\noindent  By the same argument as above, if $p \precsim_{\, n,\delta} q$, then $n \ge 1/\delta$. The relation in \eqref{eq:UH} says that $1_\cA \precsim_{\, n,\delta} 1_\cA$. The relation $p \precsim_{\, 1,1} q$ is the usual sub-equivalence relation: $p \sim q_0 \le q$. 

The relation $\precsim_{\, n,\delta}$ plays a crucial role in the proof of the main theorem, and is likely to have independent interest. We record the following obvious facts for reference.

\begin{lemma} \label{lm:n-delta-precsim} Let $\cA$ be a unital \Cs, and let $p,q \in \cA$ be projections. 
\begin{enumerate}
\item If $p \precsim_{\, n,\delta} q$ and if $\tau$ is a tracial state on $\cA$, then $\tau(p) \le \delta \tau(q)$.
\item For all $n \ge 2$, $p \precsim_{\, n, 1/n} p \oplus p \cdots \oplus p$ ($n$ summands). 
\end{enumerate}
\end{lemma}

\begin{proof} (i) is obvious. For (ii) take $v_i$ in $M_{n,1}(\cA)$ such that $v_i^*v_i = p$ and $v_iv_i^*$ is the diagonal projection in $M_n(\cA)$ with $p$ in the $i$th diagonal position and zeros elsewhere. Then $x_i = n^{-1/2}v_i$, $1 \le i \le n$, witness the relation $p \precsim_{\, n, 1/n} p \oplus p \cdots \oplus p$.
\end{proof}

\noindent Kirchberg proved the theorem below in the mid 1990s, cf.\ \cite[Theorem E]{Kir:book}, see also \cite[Theorem 4.1.10]{Ror:encyc}. At that time  it was not even known that the minimal tensor product of two simple purely infinite \Cs s is again purely infinite!

\begin{theorem}[Kirchberg] \label{thm:Kir-simple}
The minimal tensor product of two unital infinite-dimensional simple \Cs s is purely infinite if one of them is not stably finite.
\end{theorem}

\noindent Kirchberg's theorem leaves unanswered what is the finiteness property of
the minimal tensor product $\cA \otimes \cB$ of  two unital infinite-dimensional stably finite simple \Cs s $\cA$ and $\cB$. If both have a tracial state, then so does $\cA \otimes \cB$ which hence is stably finite. It is also known that  $\cA \otimes \cB$ is stably finite if both $\cA$ and $\cB$ are stably finite and one of them is quasidiagonal (see \cite[Lemma 4]{GT:QD}). We will get back to the question of finiteness properties of tensor product of two simple \Cs s in Section~\ref{sec:applications}.

In the non-simple case, Ozawa recently (but before the OpenAI proof of the main theorem of this paper) proved the following result:

\begin{theorem}[Ozawa, \cite{Ozawa:R}] There exists a (non-simple) unital MF-algebra $\cA$ such that 
$\cA \otimes \mathcal{R}$ is infinite, where $\mathcal{R}$ denotes the hyperfinite type II$_1$-factor. Hence $\mathcal{R}$ is not (separably) quasidiagonal.
\end{theorem}

\noindent We finally mention the following result from \cite{MR:traces} which potentially could offer an example of a quasitrace that is not a trace.

\begin{theorem} There exists a sequence $\{\cA_n\}_{n \ge 1}$ of unital simple nuclear separable stably properly infinite (and hence traceless) \Cs s such that $\prod_{n \ge 1} \cA_n$ is not stably properly infinite, and hence admits a quasitrace (by Theorem~\ref{QTexistThm}). 
\end{theorem}

\noindent It is not known if the \Cs{} $\prod_{n \ge 1} \cA_n$ admits a trace. If it does, then we have a sequence of simple traceless \Cs s whose product admits a trace (seemingly unrelated to any of the \Cs s $A_n$), and if it doesn't, then  $\prod_{n \ge 1} \cA_n$  possesses a quasitrace which is not a trace. The construction in the next section proving Theorem~\ref{thm:main2} also involves forming a product of \Cs s, but in a set-up where it is clear that the product is traceless, and less clear that it is not stably properly infinite. 

\subsection{Organization of the paper and how it relates to the OpenAI paper}

\noindent The main results of the OpenAI paper are \cite[Theorem 1.1 and Theorem 5.1]{openai}, the former being a consequence of the latter, which state that there exists a quasitrace that is not a trace. Theorem 5.1 of \cite{openai} is here restated as Theorem~\ref{thm:main2}, where we have chosen to emphasize the universal \Cs s $B(n,\delta)$ defined in the beginning of the next section. The proof of \cite[Theorem 5.1]{openai} is based on two ``bundle lemmas'' (Lemma 3.1 and 3.2) and Proposition 4.1 (``bundle test''). 

Lemmas 3.1, 3.2 and Proposition 4.1 of \cite{openai} are here restated as Lemmas~\ref{lm:3.1}, \ref{lm:3.2} and Proposition~\ref{prop:4.1}, and the proof of \cite[Theorem 5.1]{openai} (our Theorem~\ref{thm:main2}) is given already in Section~\ref{sec:counterexample} below, assuming the result of Proposition~\ref{prop:4.1}. Lemmas 3.1 and 3.2 of \cite{openai} are about what we refer to as \emph{dimension expanding} bundle maps between vector bundles over a given space. (In the case where the underlying space is a point, they relate to questions considered in \cite{LZ:expanders} about dimension expanding maps.) We have split the proof of 
\cite[Lemma 3.2]{openai} (our Lemma~\ref{lm:3.2}) into a case of completely positive maps between matrix algebras, treated in Section~\ref{sec:cpmaps}, and the general bundle case, which is proved in Section~\ref{sec:bundles}, where we also give the proof of \cite[Lemma 3.1]{openai} (our Lemma~\ref{lm:3.1}). 

Several of the proofs given here differ significantly from those given in \cite{openai}. We have fine tuned the proof of \cite[Proposition 4.1]{openai} (our Proposition~\ref{prop:4.1}) and can as a result improve the constants appearing in \cite[Theorem 5.1]{openai}, in particular, reducing $n=24$ to $n=8$.

In Section~\ref{sec:applications} we list a number of consequences of the main theorem, including the existence of type II$_1$ $AW^*$-factors that are not $W^*$-algebras, the existence of unital simple separable stably finite \Cs s that do not admit a tracial state, and the existence of two unital simple stably finite \Cs s whose minimal tensor product is purely infinite. In Section~\ref{sec:hyponormal} we discuss different notions of hyponormal sets of elements, which surprisingly can exist in simple stably finite \Cs s.

\section{Main result and outline of the construction} \label{sec:counterexample}

\noindent We shall state the main result on the existence of a quasitrace that is not a trace in terms of universal \Cs s as follows.
Let $n \ge 2$ be an integer and let $1/n \le \delta < 1$. Let $\cB(n,\delta)$ be the universal unital \Cs{} generated by elements $x_1, \dots, x_n$ satisfying \eqref{eq:UH}, or, equivalently, $\cB=\cB(n,\delta)$ is the universal \Cs{} generated by a $(n,\delta)$-hyponormal set, or, equivalently, the universal \Cs{} realizing the relation $1_\cB \precsim_{\, n, \delta} 1_\cB$. Clearly, $\cB(n,\delta)$ admits no tracial state, cf.\ Theorem~\ref{thm:HP}.

\begin{theorem}[OpenAI] \label{thm:main2}
$\cB(n,\delta)$ is not stably properly infinite when $n=8$ and $1/2 < \delta < 1$; therefore, $\cB(n,\delta)$ admits a quasitrace but has no tracial state.
\end{theorem}

\noindent This result corresponds to \cite[Theorem~5.1]{openai} (where $n=24$ and $\delta=2/3$). 

Using the equivalence of (i), (ii) and (iii) of Theorem~\ref{QTexistThm}, we get

\begin{proposition} \label{prop:QT-B(n,d)} Let $n \ge 2$ and $1/n \le \delta < 1$ be given. The following are equivalent:
\begin{enumerate}
\item $B(n,\delta)$ admits a quasitrace,
\item there exist a $(n,\delta)$-hyponormal set $x_1, \dots, x_n$ in some unital \Cs{} such that $C^*(x_1, \dots, x_n)$ is stably finite,
\item there exist a $(n,\delta)$-hyponormal set $x_1, \dots, x_n$ in some unital \Cs{} such that $C^*(x_1, \dots, x_n)$ is not stably properly infinite.
\end{enumerate}
\end{proposition}

\noindent In Section~\ref{sec:hyponormal} we shall say more about the set of $(n,\delta)$ satisfying the equivalent conditions above.

The verification of the following proposition constitutes the main bulk of the proof of Theorem~\ref{thm:main2}. It will be proved in Sections~\ref{sec:cpmaps} and \ref{sec:bundles}, where it is restated as 
Proposition~\ref{prop:4.1}. It involves realizing the projections $p_j$ as suitable vector bundles over a compact (finite dimensional) manifold $Y$.

For a projection $p$ in a \Cs{} $\cA$ and an integer $n \ge 1$, let $p \otimes 1_n$ denote the $n$-fold direct sum $p \oplus p \oplus \cdots \oplus p$ in $M_n(\cA)$ (or in $\cA \otimes \cK$). 

\begin{proposition} \label{prop:A_{m,R}}
 Let $m,R \ge 1$ be integers. For $n = 8$ and $1/2 < \delta < 1$ there exists a compact Hausdorff space  $Y$ and a sequence of projections $p_j \in C(Y) \otimes \cK$, $j \ge 0$, satisfying
\begin{equation} \label{eq:x-p}
p_j \precsim_{\, n,\delta} p_{j+1}, \quad  \text{\rm{for}} \; \; j \ge 0, \qquad p_0 \otimes 1_{2m} \nprecsim \bigoplus_{j=0}^R \, p_j \otimes 1_m,
\end{equation}
in $C(Y) \otimes \cK$. We can moreover arrange that the projections $\{p_j\}$ are pairwise orthogonal with strictly convergent sum $Q= \sum_{j=0}^\infty p_j$ in the multiplier algebra $\mathcal{M}(C(Y) \otimes \cK)$. 
\end{proposition}

\noindent In the notation of the above proposition, 
let $x_1^j, \dots, x_n^j \in C(Y) \otimes \cK$ witness the relation $p_j \precsim_{\, n,\delta} p_{j+1}$ in $C(Y) \otimes \cK$, i.e., $\sum_{i=1}^n (x_i^j)^* x_i^j = p_j$ and $\sum_{i=1}^n x_i^j (x_i^j)^* \le \delta \cdot p_{j+1}$, set
\begin{equation} \label{eq:xij}
x_i = \sum_{j=0}^\infty x_i^j \in Q \mathcal{M}(C(Y) \otimes \cK)Q,
\end{equation}
and note that the sum is strictly convergent. Then  $x_1, \dots, x_n$ is $(n,\delta)$-hyponormal, i.e., satisfy \eqref{eq:UH} in the unital \Cs{} $Q \mathcal{M}(C(Y) \otimes \cK)Q$, and $p_j x_i p_k = 0$ whenever $j \ne k+1$. 

The following ``stability result'' is standard. We include a proof for completeness of the exposition.

\begin{lemma} \label{lm:stable} Let $\cA$ be a unital \Cs, let $p$ be a projection in $\cA$, and let $w_1,w_2$ be elements in $\cA$ satisfying $\|w_j^*w_j-p\| < 1/2$, for $j=1,2$, and $\|w_2^*w_1\| < 1/2$. Then there exist partial isometries $v_1,v_2$ in $\cA$ satisfying $v_1^*v_1=v_2^*v_2=p$ and $v_1v_1^* \perp v_2v_2^*$.
\end{lemma}

\begin{proof} Set $\delta = \max\{\|w_1^*w_1-p\|, \|w_2^*w_2 - p\|, \|w_2^*w_1\|\} < 1/2$. Upon replacing $w_j$ with $w_jp$, which does not affect the estimates above, we may assume that $w_j = w_jp$. We then have $$(1-\delta) p \le w_j^*w_j \le (1+\delta)p, \quad j=1,2.$$ Let $f \colon \R^+ \to \R^+$ be a continuous function satisfying $f(0)=0$ and $f(t) = t^{-1/2}$, for $1-\delta \le t \le 1+\delta$, and set $u_j = w_jf(w_j^*w_j)$. Then $u_1^*u_1 = p = u_2^*u_2$. It follows that $q_1=u_1u_1^*$ and $q_2=u_2u_2^*$ are projections, which moreover satisfy
$$\|q_2q_1\| = \|u_2u_2^*u_1u_1^*\| \le \|u_2^*u_1\| = \|f(w_2^*w_2)w_2^*w_1f(w_1^*w_1)\| \le \delta(1-\delta)^{-1} < 1.$$
This implies that $q_1 \precsim 1-q_2$, i.e., that $q_1 = z^*z$ and $zz^* \le 1-q_2$, for some partial isometry $z \in \cA$.
Set $v_1 = zu_1$ and $v_2=u_2$. Then $v_j^*v_j = u_j^*u_j=p$, for $j=1,2$, and $v_1v_1^* = zq_1z^* \perp q_2 = v_2v_2^*$.
\end{proof}

\noindent Assuming we know the conclusion of Proposition~\ref{prop:A_{m,R}}, 
we shall now prove Theorem~\ref{thm:main2}. 

\bigskip
\noindent \emph{Proof of Theorem~\ref{thm:main2}}: Let $n=8$ and let $1/2 < \delta <1$. For each pair of integers $m,R$, let $Y_{m,R} = Y$,  $p_{j,m,R} = p_j$, and $Q_{m,R} = Q$ be as in Proposition~\ref{prop:A_{m,R}}. Set $\cA_{m,R} = Q_{m,R} \mathcal{M}(C(Y_{m,R}) \otimes \cK) Q_{m,R}$, and let $x_{i,m,R} \in \cA_{m,R}$ be as in \eqref{eq:xij}. Set
$$\cA = \prod_{m,R \ge 1} \cA_{m,R},$$
with associated coordinate projections $\pi_{m,R} \colon \cA \to \cA_{m,R}$. Define projections
$p_j = \{p_{j,m,R}\}$, $j \ge 0$, and elements $x_i = \{x_{i,m,R}\}$, $1 \le i \le n$, in $\cA$. Let $\cD$ be the norm-closure of the $^*$-algebra
$$\bigcup_{R \ge 1} \big\{y \in \cA : p_jyp_k = 0 \; \text{whenever} \; \; |j-k| > R \big\}.$$
Observe that all $p_j$ and $x_i$ belong to $\cD$. Set $q_R = \sum_{j=0}^R p_j \in \cD$, for each $R \ge 1$.

We assert that no matrix algebra over $\cD$ is properly infinite. Assume otherwise and let $m \ge 1$ and $t_1,t_2 \in \cD \otimes M_m(\C)$ be isometries with orthogonal range projections. Set  $u_j = t_j (p_0 \otimes 1_m)$. Then $u_1^*u_1 = u_2^*u_2 = p_0 \otimes 1_m$ and $u_1u_1^* \perp u_2 u_2^*$. Set $w_{j,R} = (q_R \otimes 1_m)u_j$, for $j = 1,2$ and $R \ge 1$. Then $\|u_j-w_{j,R}\|  \to 0$, as $R \to \infty$,  by the definition of $\cD$, so we can find $R$ large enough so that
$\|w_{j,R}^*w_{j,R}-p_0 \otimes 1_m\| < 1/2$, for $j=1,2$, and $\|w_{2,R}^*w_{1,R}\| < 1/2$. We can then apply Lemma~\ref{lm:stable} to find partial isometries  $v_1,v_2$ in the unital \Cs{} $(q_R \otimes 1_m) \cD (q_R \otimes 1_m)$  satisfying $v_1^*v_1 = v_2^*v_2 = p_0 \otimes 1_m$ and $v_1v_1^* \perp v_2v_2^*$. Now,
$$p_0 \otimes 1_{2m} \sim v_1v_1^* + v_2v_2^* \le q_R \otimes 1_m \sim 
\bigoplus_{j=0}^R p_j \otimes 1_m.$$
Applying the map $\pi_{m,R} \colon \cA \to \cA_{m,R}$ to the relation above, we get 
$$p_{0,m,R} \otimes 1_{2m} \precsim \bigoplus_{j=0}^R p_{j,m,R} \otimes 1_m$$
in $C(Y_{m,R}) \otimes \cK$, contradicting the properties of the projections $p_{j,m,R}$ in Proposition~\ref{prop:A_{m,R}}.

This shows that $M_m(\cD)$ is not properly infinite for all $m \ge 1$; hence  $C^*(x_1, \dots, x_n) \subseteq \cD$ is not stably properly infinite. By Proposition~\ref{prop:QT-B(n,d)}, we conclude that also $B(n,\delta)$ is not stably properly infinite, and therefore admits a quasitrace.
\hfill $\square$

\begin{remark} Following the proof above, one can obtain the conclusion of Theorem~\ref{thm:main2}, for any $(n,\delta)$ with $n \ge 2$ and $1/n \le \delta < 1$, if, for each pair of integers $m,R$, there exist a unital \Cs{} $\cA$, pairwise orthogonal projections $\{p_j\}_{j \ge 0}$ in $\cA$, and $x_1, \dots, x_n \in \cA$ satisfying \eqref{eq:UH} and such that $p_jx_ip_k = 0$, whenever $j \ne k+1$, and such that $p_0 \otimes 1_{2m} \nprecsim \bigoplus_{j=0}^R p_j \otimes 1_m$. 
\end{remark}

\section{Dimension expanding completely positive maps} \label{sec:cpmaps}

\noindent 
The main result of this section is Proposition~\ref{prop:3.2} about dimension expanding completely positive maps between matrix algebras. It is a special case of Lemma~\ref{lm:3.2} in the next section, which is a statement about vector bundles. We single out the matrix case to make the exposition more accessible and because we find the matrix statement to have independent interest.  We first state a known convexity result that we shall need.

\begin{lemma} \label{lm:convex} Let $d \ge 1$,  let $v_1, \dots, v_n$ be non-zero vectors in $\C^d$, and let $\lambda_1, \dots, \lambda_n \in \R$. It follows that the function
$$f(t) = \log\Big( \det\big(1_d +\sum_{j=1}^n e^{\lambda_j t} \, v_jv_j^*\big) \Big), \quad t \in \R,$$
is convex,  where $v_jv_j^* \in M_d(\C)$, $1 \le j \le n$,  are the rank one matrices given by $v \mapsto \langle v, v_j\rangle v_j$, for $v \in \C^d$. Moreover, if $\lambda_j \ne 0$, for at least one $j$, then $f$ is strictly convex.
\end{lemma}

\noindent We refer to \cite[Lemma 4]{NT:convexity} for a proof of this fact. To apply this lemma we need to rewrite $1_d +\sum_{j=1}^n e^{\lambda_j \cdot t} \, v_jv_j^*$ as a sum of the form $\sum_{\ell} e^{\mu_\ell \cdot t}w_\ell w_\ell^*$, for some $w_\ell \in \C^d$. We can do so using the identity $1_d = \sum_{k=1}^d e^{\lambda_k \cdot t} e_ke_k^*$, with $\lambda_k=0$
 and where $\{e_k\}$ is an orthonormal basis for $\C^d$. Inspecting the proof in the reference, we see that $f$ is strictly convex, when $\lambda_j \ne0$ for at least one $j$. A step in the proof of (strict) convexity is to rewrite $f$ (in our lemma) in the form
$$f(t) = \log\Big(\sum_{S \subseteq [n]} b_S \, e^{\lambda_S \cdot t}\Big),$$
for some non-negative constants $b_S$, at least some of which are non-zero (since $b_{\{j\}} = \lambda_j$, for all $1 \le j \le n$), and where $\lambda_S = \sum_{j\in S} \lambda_j$ and $\lambda_\emptyset = 0$.

Let $\varphi \colon M_{d_1}(\C) \to M_{d_2}(\C)$ be a completely positive map, and let $\gamma > 1$. We shall say that $\varphi$ is a \emph{$\gamma$-dimension expander} if $\mathrm{rank}(\varphi(e)) \ge \gamma \cdot \mathrm{dim}(e)$, for all projections $e \in M_{d_1}(\C)$, cf.\ \cite{LZ:expanders}. If $\varphi$ is a $\gamma$-dimension expander, then, necessarily, $d_2 \ge \gamma \cdot d_1$. Let $M_{d}(\C)^+$ and $M_{d}(\C)^{++}$ denote the set of positive, respectively, positive definite elements in $M_d(\C)$. The function $G$ in the proposition is a variant of Gurvits' capacity of a completely positive map, \cite[Section 4]{Gurvits}, see also \cite{SH}.

\begin{proposition} \label{prop:3.2} 
Let $\varphi \colon M_{d_1}(\C) \to M_{d_2}(\C)$ be a completely positive $\gamma$-dimension expander, for some integer $\gamma \ge 2$, with Kraus operators $x_1, \dots, x_n \in M_{d_2,d_1}(\C)$, that is, $\varphi(a) = \sum_{i=1}^n x_i a x_i^*$, for $a \in M_{d_1}(\C)$. Let $1 \le \eta < \gamma$.

Define $G \colon M_{d_1}(\C)^{++} \to \R$ by
\begin{equation} \label{eq:3.2-G}
G(h) = \log \big( \det(1_{d_2} + \varphi(h)\big) - \eta \cdot \log(\det(h)), \quad h \in M_{d_1}(\C)^{++}.
\end{equation}

It follows that there is a unique $h_1 \in M_{d_1}(\C)^{++}$ which minimizes $G$. Moreover, if we set $h_2 = 1_{d_2} + \varphi(h_1) \in M_{d_2}(\C)^{++}$ and $y_i = \eta^{-1/2} h_2^{-1/2} x_i h_1^{1/2}$, for $1 \le i \le n$, then
\begin{equation} \label{eq:3.2-UH}
\sum_{i=1}^n y_i^*y_i = 1_{d_1}, \qquad \sum_{i=1}^n y_iy_i^* \le \eta^{-1} 1_{d_2}.
\end{equation}

Define $\psi \colon  M_{d_1}(\C) \to M_{d_2}(\C)$ by 
$$\psi(a) = \eta^{-1}  \cdot h_2^{-1/2} \varphi\big(h_1^{1/2} a h_1^{1/2}\big) h_2^{-1/2}, \quad a \in M_{d_1}(\C).$$ Then $\psi$ has Kraus operators $y_1, \dots, y_n \in M_{d_2,d_1}(\C)$, and hence is completely positive, trace preserving\footnote{By trace preserving we mean that $\Tr_{d_2}(\psi(a)) = \Tr_{d_1}(a)$, for all $a \in M_{d_1}(\C)$ with respect to the un-normalized traces $\Tr_{d_1}$ and $\Tr_{d_2}$.}, and satisfies $\|\psi\| = \|\psi(1_{d_1})\| \le \eta^{-1}$.
\end{proposition}

\begin{proof} Suppose that we have shown that there exists a minimizer $h_1$ in $M_{d_1}(\C)^{++}$ for $G$, and let $h_2$ be as in the proposition. Take a self-adjoint element $k$ in $M_{d_1}(\C)$, and observe that $h_1+tk \in M_{d_1}(\C)^{++}$, for $t \in (-\ep_0,\ep_0)$, for some $\ep_0 >0$. Put $\rho(t) = G(h_1+tk)$, for $t \in (-\ep_0,\ep_0)$. Using that $\log(\det(h)) = \Tr(\log(h))$, for all $h \in M_{d}(\C)^{++}$, where $\Tr$ is the standard (un-normalized) trace on $M_d(\C)$, and that $h_1$ minimizes $G$, we see that
\begin{eqnarray*}
0 = \rho'(0) &=& \Tr\big((1_{d_2}+\varphi(h_1))^{-1} \varphi(k)\big) - \eta \, \Tr(h_1^{-1} k) \\
&=& \Tr\big(\big[h_2^{-1}\varphi(k) -\eta h_1^{-1}k\big]\big) = \Tr\big( \big[\sum_{i=1}^n x_i^* h_2^{-1}x_i - \eta h_1^{-1}\big] k\big).
\end{eqnarray*}
As this holds for all self-adjoint $k$ we conclude that $\sum_{i=1}^n x_i^* h_2^{-1}x_i = \eta h_1^{-1}$. With $y_i$ as defined in the proposition, we therefore see that
\begin{eqnarray*}
\sum_{i=1}^n y_i^*y_i & \! = \! & \eta^{-1} \sum_{i=1}^n h_1^{1/2}x_i^* h_2^{-1}x_i h_1^{1/2} = 1_{d_1},\\
\sum_{i=1}^n y_iy_i^* & \! = \! &\eta^{-1} \sum_{i=1}^n h_2^{-1/2} x_i h_1 x_i^* h_2^{-1/2} 
 = \eta^{-1} h_2^{-1/2} \varphi(h_1) h_2^{-1/2}  \le \eta^{-1} h_2^{-1/2}h_2h_2^{-1/2} = \eta^{-1} 1_{d_2},
\end{eqnarray*}
so \eqref{eq:3.2-UH} holds. The other part of the proposition is an immediate consequence of the first part.

We proceed to show that $G$ has a minimizer in $M_{d_1}(\C)^{++}$. 
For each $1 \le s \le d$ and each positive $h$ in $M_d(\C)$, let $\mu_s(h)$ denote the $s$th largest eigenvalue of $h$, so that $\mu_1(h), \dots, \mu_d(h)$ is a list of the eigenvalues of $h$ in decreasing order. 

As remarked earlier, the assumption that $\varphi$ is a $\gamma$-dimension expander implies that $d_2 \ge \gamma d_1$. A compactness argument and the assumption that $\varphi$ is a $\gamma$-dimension expander show that there exists $\ep >0$ such that $\mu_{\gamma s}(\varphi(p)) \ge \ep$, for all $1 \le s \le d_1$ and all non-zero projections $p$ in $M_{d_1}(\C)$ of rank $s$. It follows that
\begin{equation} \label{eq:3-1}
\mu_{\gamma s}(\varphi(h)) \ge \ep \mu_s(h), \qquad 1 \le s \le d_1,
\end{equation}
for every $h \in M_{d_1}(\C)^{++}$, because $h \ge \mu_s(h) p_s$, where $p_s$ is the projection onto the $s$-dimensional subspace spanned by the eigenvectors corresponding to the $s$ largest eigenvalues of $h$. It follows from \eqref{eq:3-1} that  
$$1+\mu_{t}(\varphi(h)) \ge 1+ \mu_{\gamma s}(\varphi(h)) \ge 1+\ep \mu_s(h),$$
for $1 \le s \le d_1$ and  $\gamma (s-1) < t \le \gamma s$.  This implies that
\begin{equation} \label{eq:3-2}
\log\big(\det(1_{d_2} + \varphi(h))\big) = \sum_{t=1}^{d_2} \log\big(1+\mu_t(\varphi(h)\big) \ge \gamma \, \sum_{s=1}^{d_1} \log(1+\ep \mu_s(h)), 
\end{equation}
for $h \in M_{d_1}(\C)^{++}$. Define $L \colon \R^+ \to \R$ by $L(t) = \gamma \log(1 + \ep t) - \eta \log(t)$. By the assumption that $\gamma > \eta \ge 1$ we see that $\lim_{t \to 0+} L(t) = \infty = \lim_{t \to \infty}L(t)$. 
By \eqref{eq:3-2}, for $h \in  M_{d_1}(\C)^{++}$,
\begin{eqnarray*}
\sum_{s=1}^{d_1} L(\mu_s(h))  &=& 
\sum_{s=1}^{d_1}\big[\gamma \log(1 + \ep \mu_s(h)) - \eta \log(\mu_s(h))\big] \\
&\le& \log\big(\det(1_{d_2} + \varphi(h))\big) - \eta \,  \log(\det(h))  = G(h).
\end{eqnarray*}
With $c := \min\{L(t) : t \in (0,\infty)\}$ (the minimum is attained by the property of $L$ stated above; it may be negative), we have  
$ L(\mu_s(h)) \le G(h) - (d_1-1) c$, for all $1 \le s \le d_1$. Consider the set $\cC$ of all $h \in M_{d_1}(\C)^{++}$ for which $G(h) \le G(1_{d_1})$. 
The set $$I = \{t \in (0,\infty) : L(t) \le G(1_{d_1}) -(d_1-1)c\}$$ is non-empty and compact (by the property of $L$), and the spectrum of each $h \in \cC$ is contained in $I$, because $L(\mu_s(h)) \le G(1_{d_1}) - (d_1-1)c$, for all $h \in \cC$. It follows that $\cC$ is compact. Take a minimizer $h_1$ for $G$ within $\cC$. Then $h_1$  is the desired (global) minimizer for $G$ by the definition of $\cC$.

We now show that the minimizer $h_1$ for $G$ is unique. Suppose, to reach a contradiction, that $h_0$ in $M_{d_1}(\C)^{++}$  is another minimizer for $G$. Set $k = \log(h_0^{-1/2}h_1h_0^{-1/2})$, which is a self-adjoint element of $M_{d_1}(\C)$, and set 
$$h(t) = h_0^{1/2} e^{tk} h_0^{1/2},  \quad t \in \R.$$
Then $h(0)=h_0$ and $h(1) = h_1$, so $t \mapsto G(h(t))$ attains its minimum at $t=0$ and $t=1$. We shall reach a contradiction by showing that the map  $t \mapsto G(h(t))$ is strictly convex, if $h_0 \ne h_1$. Now,
\begin{equation} \label{eq:G}
G(h(t)) = \log\big(\det\big[1_{d_2} + \varphi(h(t))\big]\big) - \eta \log\big(\det(h(t))\big).
\end{equation}
The second term is linear:
$$
\log(\det(h(t)))= \log(\det(h_0)) + \log(\det(e^{tk})) 
=   \log(\det(h_0))+t \, \Tr(k).
$$
Choose eigenvectors $f_1, \dots, f_{d_1}$ for $k$ and let $\lambda_1, \dots, \lambda_{d_1}$ be the corresponding eigenvalues, which are not all zero (as $k \ne 0$). Write $e^{tk} =\sum_{j=1}^{d_1} e^{t\lambda_j} f_jf_j^*$ and set $v_{ij} = x_i h_0^{1/2} f_j$, $1 \le i \le n$ and $1 \le j\le d_1$. Then
\begin{equation*}
1_{d_2} + \varphi(h(t)) =1_{d_2} + \sum_{i=1}^n x_i h_0^{1/2} e^{tk} h_0^{1/2}x_i^* 
= 1_{d_2} + \sum_{i=1}^n \sum_{j=1}^{d_1} e^{t\lambda_j} \, v_{ij} v_{ij}^*.
\end{equation*}
The first term in \eqref{eq:G} is strictly convex by Lemma~\ref{lm:convex} and the equation above, and we already noted  that the second term is linear, so $t\mapsto G(h(t))$ is strictly convex as wanted.
\end{proof}

\noindent Note that if $\varphi \colon M_{d_1}(\C) \to M_{d_2}(\C)$ is a trace preserving completely positive map, i.e., a quantum channel, whose Kraus operators satisfy \eqref{eq:3.2-UH}, then $\varphi$ is an $\eta$-dimension expander. Indeed, take any non-zero projection $p$ in $M_{d_1}(\C)$ with $\Tr_{d_1}(p)=\mathrm{dim}(p)=r$. Then $\|\varphi(p)\| \le \eta^{-1}$ and $\Tr_{d_2}(\varphi(p)) = r$, which forces $\mathrm{rank}(\varphi(p)) \ge \eta r$. Hence, possibly except for the equality case, we can think of Proposition~\ref{prop:3.2} as a \emph{characterization} of $\gamma$-dimension expanders.

\section{Dimension expanders between vector bundles} \label{sec:bundles}

\noindent We shall in this section prove Proposition~\ref{prop:A_{m,R}} in the shape of Proposition~\ref{prop:4.1}. This will complete the proof of Theorem~\ref{thm:main2}. The proof involves finding dimension expanders between certain vector bundles.

For completeness, we first summarize some general facts about vector bundles (cf.\ 
\cite[1.7.1]{BlackadarKTheory}).
Let $Y$ be a compact Hausdorff space.
For a complex vector bundle $E$ over $Y$, let $\pi_E \colon E \to Y$ denote the projection onto the base space, and for each $y \in Y$, let $E_y = \pi_E^{-1}(\{y\})$ denote the fiber over $y \in Y$, which is a complex vector space, whose dimension, $n$, is independent of $y$ if $Y$ is connected, and is referred to as the \emph{rank} of $E$. Vector bundles are by definition locally trivial, which means that each $y \in Y$ has an open neighborhood $O \subseteq Y$ such that $\pi_E^{-1}(O) \cong O \times \C^n$. 

A (complex) bundle map $T \colon E \to F$ between complex vector bundles $E$ and $F$ over $Y$ is a continuous map that for each $y \in Y$ restricts to a linear map $T_y \colon E_y \to F_y$.  Denote by $\Hom_Y(E,F)$ the set of bundle maps from $E$ to $F$.  
The set of (complex) vector bundles over $Y$
forms a category with bundle maps as morphisms.  

To each complex vector bundle $E$ over $Y$ corresponds the $C(Y)$-module $\Gamma(E)$
of continuous sections, continuous functions $f:Y\to E$ with $f(y)\in E_y$ for all
$y\in Y$.  $\Gamma(E)$ is a finitely generated projective $C(Y)$-module.  The map
$E\mapsto\Gamma(E)$ gives a functor from the category of complex vector bundles
over $Y$ and the category of finitely generated projective $C(Y)$-modules.

There is also a correspondence with projections in $C(Y) \otimes \cK$, where $\cK$ is the compact operators on a separable Hilbert space $\cH$.  In one direction, for $p \in C(Y) \otimes \cK = C(Y,\cK)$ we associate the vector bundle $$E(p) =
\{(y,v) : y \in Y, \; \; v \in p(y)\cH\},$$ where $p(y)\cH$ is the finite dimensional range of the compact projection $p(y)$. Conversely, if $E$ is a complex vector bundle over $Y$, then $E$ can be complemented to a trivial bundle $Y \times \C^n$ over $Y$ by Swan's theorem. Hence $E = E(p)$, for some projection $p = p_E$ in $C(Y, M_n(\C)) = C(Y) \otimes M_n(\C) \subset C(Y) \otimes \cK$.  The projection $p_E$ is  only defined up to unitary equivalence (homotopy).

There is, in fact, a natural one-one correspondence between
\begin{enumerate}
    \item Isomorphism classes of complex vector bundles over $Y$.
    \item Isomorphism classes of finitely generated projective $C(Y)$-modules.
    \item Homotopy classes of projections in $C(Y)\otimes\cK$.
\end{enumerate}
Each of these has a semigroup operation (Whitney sum, direct sum, and orthogonal sum
respectively), and the correspondences are semigroup isomorphisms.

Identifying a vector bundle $E$ with $E(p)$ as above, we automatically get a Euclidean structure on all fibers of $E$. We can in this way define the adjoint $T^* \colon F \to E$ of $T$ (by taking adjoint point-wise). If $S, T \colon E \to E$ are self-adjoint bundle maps, then we write $S \le T$ if $S_y \le T_y$, for all $y \in Y$. Denote by $I_E$ the identity map on $E$ given by $(I_E)_y = \Id_{E_y}$, for all $y \in Y$.  Under the identification above, we can identify bundle maps $T \in \Hom_Y(E,F)$ with elements $x$ in 
 $p_F (C(Y) \otimes \cK) p_E \subseteq C(Y) \otimes \cK$, whereby $T^*$ corresponds to $x^* \in  p_E (C(Y) \otimes \cK) p_F$. 

If $Y$ is a smooth manifold, we can do all of the above in the smooth setting.
If $E$ is a smooth complex vector bundle over $Y$ (cf.\ \cite{HirschDifferential}), denote
by $\Gamma^\infty(E)$ the $C^\infty(Y)$-module of smooth sections, which is finitely
generated and projective.  If $E$ and $F$ are smooth complex vector bundles over $Y$,
denote by $\Hom_Y^\infty(E,F)$ the set of smooth bundle maps from $E$ to $F$.
Then $\Gamma^\infty(E)$ and $\Hom_Y^\infty(E,F)$ are dense in $\Gamma(E)$ and
$\Hom_Y(E,F)$ respectively, and as above we get a one-one correspondence between
\begin{enumerate}
    \item Isomorphism classes of smooth complex vector bundles over $Y$.
    \item Isomorphism classes of finitely generated projective $C^\infty(Y)$-modules.
    \item Homotopy classes of projections in $C^\infty(Y,\cK)$.
\end{enumerate}
which are semigroup isomorphisms.  Adjoints also work correspondingly.

There is also an obvious ``forgetful functor'' from the second picture to the
first, since a smooth vector bundle ``is'' a topological vector bundle.  It
is in fact an equivalence, but we will not need to use this.

The definition below translates the definition of $(n,\delta)$-comparison of projections in a \Cs{}, given in Definition~\ref{def:n-delta-comp}, to $(n,\delta)$-comparison of complex vector bundles. 

\begin{definition} \label{def:n-delta-comp-bundles}
Let $Y$ be a compact Hausdorff space, and let $E,F$ be complex vector bundles over $Y$. Let $n \ge 1$ and $1/n \le \delta \le 1$. Write $E \precsim_{\, n,\delta} F$ if there exist $X_1, \dots, X_n \in \Hom_Y(E,F)$ satisfying $\sum_{i=1}^n X_i^* X_i = I_E$ and $\sum_{i=1}^n X_iX_i^* \le \delta \cdot I_F$. 
\end{definition}

\noindent If $p_E$ and $p_F$ are the projections in $C(Y) \otimes \cK$ corresponding to the vector bundles $E$ and $F$, then $E \precsim_{n,\delta} F$ if and only if $p_E \precsim_{n,\delta} p_F$.

The next two lemmas provide conditions under which one has $(n,\delta)$-comparison of two vector bundles. The first lemma translates Proposition~\ref{prop:3.2} to the setting of vector bundles. 

\begin{lemma} \label{lm:3.2} Let $Y$ be a compact manifold and let $E,F$ be complex vector bundles over $Y$. Let $n \ge 2$ and $1/2 < \delta < 1$. 
Then $E \precsim_{\, n,\delta} F$ if there exist $T_1, \dots, T_n \in \Hom_Y(E,F)$ such that 
\begin{equation} \label{eq:3.2}
\mathrm{dim} \Big( \sum_{i=1}^n (T_i)_y (V)\Big) \ge 2 \, \mathrm{dim}(V),
\end{equation}
for all $y \in Y$ and all non-zero sub-spaces $V \subseteq E_y$. 
\end{lemma}

\noindent We remark that each $(T_i)_y (V)$ is a subspace of $F_y$ and that $\sum_{i=1}^n (T_i)_y (V)$ is the subspace of $F_y$ spanned by these subspaces. 

\begin{proof} As remarked above, we can equip each fiber in the vector bundles $E$ and $F$ with a Euclidean structure. Let $\mathcal{L}(E_y)$ and $\mathcal{L}(F_y)$ denote the set of linear endomorphisms on $E_y$ and $F_y$, respectively, which are isomorphic to full matrix algebras $M_{d_E}(\C)$ and $M_{d_F}(\C)$, respectively, where $d_E$ and $d_F$ are the ranks of $E$ and $F$, respectively.

For each $y \in Y$ consider the linear maps $(T_i)_y \colon E_y \to F_y$ and the completely positive map
$\Phi_y \colon \mathcal{L}(E_y) \to \mathcal{L}(F_y)$ given by 
$$\Phi_y(S) = \sum_{i=1}^n (T_i)_y S (T_i)_y^*, \quad S \in \mathcal{L}(E_y).$$
We see from  \eqref{eq:3.2} that $\Phi_y$ is a $2$-dimension expander, cf.\ the definition above Proposition~\ref{prop:3.2}.
Indeed, let $P \in  \mathcal{L}(E_y)$ be a non-zero projection of rank $s$, and let $V \subseteq E_y$ be the range of $P$. Set $W = \sum_{i=1}^n (T_i)_y (V)$. Then the range of $\Phi_y(P)$ is equal to $W$,  and $\mathrm{dim}(W) \ge 2 \, \mathrm{dim}(V)$ by \eqref{eq:3.2}.

We shall now apply Proposition~\ref{prop:3.2} with $\gamma = 2$, $\eta = \delta^{-1} < 2$, and the function $G=G_y \colon \mathcal{L}(E_y)^{++} \to \R$, defined in \eqref{eq:3.2-G}, where $\varphi$ is replaced with $\Phi_y$. By 
Proposition~\ref{prop:3.2}, for each $y \in Y$, the function $G_y$ attains its global minimum  at some unique 
 $(H_1)_y \in \mathcal{L}(E_y)^{++}$. Inspection of the proof of Proposition~\ref{prop:3.2}  shows that there exist $0 < r_1 \le r_2 < \infty$, such that $r_1 \cdot I_{E_y} \le (H_1)_y \le r_2 \cdot I_{E_y}$, for all $y \in Y$. Indeed, by compactness of $Y$, there exists $\ep >0$ such that $\mu_{2 s}(\Phi_y(P)) \ge \ep$, for all $y \in Y$, all $1 \le s \le d_E$, and all projections $P \in \mathcal{L}(E_y)$ (because $\mu_{2 s}(\Phi_y(P)) >0$ for all  such $y$, $s$ and $P$, by the assumed $2$-dimension expansion property of $\Phi_y$). Let $L$ be as defined in Proposition~\ref{prop:3.2}  with this value of $\ep$, set 
 $$c = \min\{L(t) : t \in (0,\infty)\}, \qquad T_0 = \max\{G_y(I_{E_y}) : y \in Y\} - (d_E-1)c.$$ 
 By the definition of $L$ there exist $0 < r_1 \le r_2 < \infty$ such that $L(t) \le T_0$ implies $t \in [r_1,r_2]$. The claim about the spectrum of $(H_1)_y$ now follows as in the proof of Proposition~\ref{prop:3.2}.

We assert that $H_1 \colon E \to E$ is a continuous bundle map. It is by definition a bundle map, and we must show it is continuous. It suffices to check continuity of the restriction $(H_1)_O$ of $H_1$ to any  open subset $O \subseteq Y$ over which $E$ and $F$ are trivial, i.e., $E_O \cong O \times \C^{d_E}$ and $F_O \cong O \times \C^{d_F}$.  Using this trivialization of $E$ and $F$ over $O$ we have $(H_1)_y \in M_{d_E}(\C)^{++}$, for each $y \in O$. We must show that the map $y \to (H_1)_y$ is continuous on $O$. By continuity of $y \mapsto \Phi_y$, we see that the map 
 \begin{equation} \label{eq:3.2a}
 (y,H) \in O \times M_{d_E}(\C)^{++} \mapsto G_y(H) \in \R,
 \end{equation}
 is continuous.  The set of all $H \in M_{d_E}(\C)^{++}$ satisfying $r_1 \cdot I_{d_E} \le H \le r_2 \cdot I_{d_E}$ is compact. 
 To show continuity of the map $y \to (H_1)_y$ it therefore suffices to show that if $\{y_k\}$ is a sequence in $O$ converging to $y_0 \in O$, and if the sequence  $\{(H_1)_{y_k}\}$ converges to $H_0 \in  M_{d_E}(\C)^{++}$, then $H_0 = (H_1)_{y_0}$. By continuity of the map in \eqref{eq:3.2a}, and with $m_y$ denoting the minimum value of the function $G_y$, we get
 $$G_{y_0}(H_0) = \lim_{k \to \infty} G_{y_k}((H_1)_{y_k}) = \lim_{k\to\infty} m_{y_k} \le  \lim_{k \to \infty} 
 G_{y_k}((H_1)_{y_0}) = m_{y_0} \le G_{y_0}(H_0).$$
 Hence $H_0$ is a minimizer of $G_{y_0}$. By uniqueness of the minimizer, established in the proof of Proposition~\ref{prop:3.2}, we conclude that $H_0=(H_1)_{y_0}$, as desired. 
 
Set $(H_2)_y = I_{F_y} + \Phi_y((H_1)_y)$. Then $H_2$ is also a continuous bundle map. 
We can now define $X_i = \eta^{-1/2} \, H_2^{-1/2} T_i H_1^{1/2}$, for $1 \le i \le n$. Then each $X_i \colon E \to F$ is a continuous bundle map, and by the conclusion of Proposition~\ref{prop:3.2}, $\sum_{i=1}^n X_i^*X_i = I_{E}$ and $\sum_{i=1}^n X_i X_i^* \le \delta I_F$, since these relations hold fiber-wise. This shows that $E \precsim_{\, n, \delta} F$.
\end{proof}

\noindent
Condition \eqref{eq:3.2} above can be realized under the conditions stated in the lemma below. 

\begin{lemma} \label{lm:3.1} Let $Y$ be a smooth compact complex manifold of complex dimension $d_Y$, and let $E,F$ be smooth complex vector bundles over $Y$ of (complex) rank $d_E$ and $d_F$, respectively. Let $n \ge 1$ be an integer. Then there exist $T_1, \dots, T_n \in \Hom_Y(E,F)$, which further can be taken to be smooth,  satisfying
\begin{equation} \label{eq:3.1c}
\mathrm{dim} \Big( \sum_{i=1}^n (T_i)_y (V)\Big) > t,
\end{equation}
for all $y \in Y$, for all pairs of integers $(s,t)$ satisfying
\begin{equation} \label{eq:3.1}
 1 \le s \le d_E, \quad 1 \le t \le d_F, \quad (n s - t)\cdot (d_F-t) - s\cdot (d_E - s) > d_Y,
\end{equation}
and for all subspaces $V \subseteq E_y$ with $\dim(V) = s$.

The statement also holds when $Y$ is a point, in which case $E = \C^{d_E}$, $F= \C^{d_F}$, $d_Y=0$, and $T_i \colon \C^{d_E} \to \C^{d_F}$, $1 \le i \le n$, are just linear maps. 
\end{lemma}

\begin{proof} The first step of the proof is to show that we can select a finite dimensional subspace $\mathcal{W}$ of $\Hom_Y^\infty(E,F)$  consisting of smooth bundle maps $E \to F$, such that $\{T_y : T \in \mathcal{W}\} = \Hom_\C(E_y,F_y)$, for all $y \in Y$. To construct $\mathcal{W}$, choose a finite open cover $\{O_k\}$ of $Y$ such that both $E$ and $F$ are trivial over each $O_k$, i.e., $E_{O_k} \cong O_k \times \C^{d_E}$ and $F_{O_k} \cong O_k  \times \C^{d_F}$, and let $\phi_k$
be a smooth map from $Y$ to $[0,1]$ which is non-zero precisely on $O_k$.

Choose a basis for $\Hom_\C(\C^{d_E}, \C^{d_F})$, extend each element in this basis to a constant function in  $\Hom_{O_k}^\infty(E_{O_k}, F_{O_k})$, multiply these constant functions by $\phi_k$, and then view them as smooth bundle maps in $\Hom_Y^\infty(E,F)$. Denote the resulting set of functions by $\cB_k$.
Set $\mathcal{B}=\bigcup_k \mathcal{B}_k$ and define $\mathcal{W}$ to be the span of $\mathcal{B}$. Then  $\mathcal{W}$ is as desired.  Let $d_\mathcal{W}$ and $d_{\mathcal{W}^n} = n \cdot d_\mathcal{W}$ denote the complex dimension of $\mathcal{W}$, respectively, $\mathcal{W}^n$.  (This argument is similar to the proof that $\Hom_Y^\infty(E,F)$ is
finitely generated as a $C^\infty(Y)$-module.) 

Take $(s,t)$ satisfying \eqref{eq:3.1}. 
Using a simple case of Sard's theorem, we shall show that the set of tuples $(T_1, \dots, T_n) \in \mathcal{W}^n$, for which there exist $y \in Y$ and $V \subseteq E_y$ with $\dim(V) = s$ such that $\dim\big(\sum_{i=1}^n (T_i)_y(V)\big) \le t$, thus violating the conclusion of the lemma, is a Lebesgue null set in $\mathcal{W}^n$. Since there are only finitely many such $(s,t)$, it will then follow that the set of tuples $(T_1, \dots, T_n) \in \mathcal{W}^n$ satisfying the conclusion of the lemma is a co-null set, hence non-empty.

Accordingly, fix $(s,t)$ satisfying \eqref{eq:3.1}. For any  finite dimensional complex vector space $U$  and $0 \le m \le \dim(U)$, let $\Gr_m(U)$ denote the (compact) Grassmannian manifold consisting of all $m$-dimensional subspaces of $U$. It has complex dimension $m(\dim(U)-m)$. Consider the manifold
$$Z = \{(y,V,U) : y \in Y, \; V \in \Gr_s(E_y), \; U \in \Gr_t(F_y)\}.$$
Equip $Z$ with the structure of a manifold given locally as follows: On each open subset $O \subseteq Y$ on which $E$ and $F$ are trivial, i.e., $E_O \cong O \times \C^{d_E}$ and $F_O \cong O \times \C^{d_F}$, we have $\pi_Y^{-1}(O) \cong O \times \Gr_s(\C^{d_E}) \times \Gr_t(\C^{d_F})$, where 
$\pi_Y \colon Z \to Y$ is the projection map onto the $y$-coordinate,  giving $\pi_Y^{-1}(O)$ a natural structure as a smooth manifold. Overlapping charts are glued together via the transition maps gluing together overlapping charts for $E$ and $F$ to give a manifold structure on $Z$.  

The complex dimension of $Z$ is $d_Z = d_Y + s(d_E-s) + t(d_F-t)$. Consider the complex vector bundle $G$ over $Z$ with fibres
$$G_{(y,V,U)} = \Hom_\C(V,F_y/U)^n, \qquad (y,V,U) \in Z,$$
and consider also the trivial bundle $Z \times \mathcal{W}^n$ over $Z$. Define $\Phi \in \Hom_Z(Z \times \mathcal{W}^n, G)$ on each fiber $(y,V,U) \in Z$ by
$$\Phi_{(y,V,U)} \colon \mathcal{W}^n \to  \Hom_\C(V,F_y/U)^n, \qquad \Phi_{(y,V,U)}(T_1, \dots, T_n) = (\varphi_1, \dots, \varphi_n),$$ 
where $T_i \in \mathcal{W}$ and $\varphi_i \colon V \to F_y/U$ is the restriction of $(T_i)_y \colon E_y \to F_y$ to $V \subseteq E_y$ composed with the quotient mapping $F_y \to F_y/U$, for each $1 \le i \le n$.

By construction of $\mathcal{W}$, the evaluation map $\mathrm{ev}_y \colon \mathcal{W} \to \Hom_\C(E_y,F_y)$ is surjective, for each $y \in Y$. As each homomorphism $V \to F_y/U$ extends to a homomorphism $E_y \to F_y/U$, we see that $\Phi_z$ is surjective, for each $z=(y,V,U) \in Z$. We conclude that the dimension of $\mathrm{Ker}(\Phi_z) \subseteq \mathcal{W}^n$ is constant in $z$. This implies that
$$K = \big\{(z,v) : z \in Z, \; v \in \mathrm{Ker}(\Phi_{z})\big\} \subseteq Z \times \mathcal{W}^n,$$
is a complex vector bundle over $Z$, which by definition is a sub-bundle of the trivial bundle 
$Z \times \mathcal{W}^n$. By construction, each $(T_1, \dots, T_n)$ in $\mathcal{W}^n$ consists of smooth bundle maps, which implies that $K$ is a smooth vector bundle. The map 
$\Psi \colon K \to \mathcal{W}^n$, defined to be the composition of the inclusion mapping $K \subseteq Z \times \mathcal{W}^n$ and the projection mapping $Z \times \mathcal{W}^n \to \mathcal{W}^n$, is smooth. 
The complex dimension of $K$ is
\begin{eqnarray*}
d_K &=& d_Z + d_{\mathcal{W}^n} - \mathrm{dim}_\C\big(\Hom_\C(V,F_y/U)^n\big)\\
&=& d_Y+s(d_E-s)+t(d_F-t) +d_{\mathcal{W}^n} - ns(d_F-t)  \\
&=&  d_{\mathcal{W}^n} - \big((ns-t)(d_F-t) -s(d_E-s) - d_Y\big) < d_{\mathcal{W}^n},
\end{eqnarray*}
the latter inequality by \eqref{eq:3.1}.

Let $(T_1, \dots, T_n) \in \mathcal{W}^n$ be given. Then $\Phi_{(y,V,U)}(T_1, \dots, T_n)=0$, for some $(y,V,U) \in Z$, if and only if $(T_i)_y(V) \subseteq U$, for $1 \le i \le n$, or, equivalently, if and only if $\sum_{i=1}^n (T_i)_y(V) \subseteq U$. We claim that the following conditions are equivalent:
\begin{itemize}
\item[(a)] $(T_1, \dots, T_n) \in \mathcal{W}^n$ fails to satisfy \eqref{eq:3.1c}, for the given $s,t$.
\item[(b)] $\Phi_{(y,V,U)}(T_1, \dots, T_n) = 0$, for some $(y,V,U) \in Z$,
\item[(c)] $(T_1, \dots, T_n) \in \Psi(K)$.
\end{itemize}
The equivalence of (a) and (b) was shown above. Property (c) holds if and only if there exists $z=(y,V,U) \in Z$ such that $(z,(T_1, \dots, T_n)) \in K$, i.e., such that $\Phi_z(T_1, \dots, T_n) = 0$, which is (b).

As $\Psi$ is smooth and the dimension of $K$ is strictly smaller than the dimension of $\mathcal{W}^n$, Sard's theorem (cf.\ \cite[3.1.2]{HirschDifferential}) yields that $\Psi(K)$ has Lebesgue measure zero in $ \mathcal{W}^n$. This completes the proof.
\end{proof}

\noindent 
The following corollary to the  previous lemma  will be used in the proof of Proposition~\ref{prop:4.1} below. 

\begin{corollary} \label{cor:C^n} Let $\ell \ge 1$ and $n \ge 5$ be integers, and put $\alpha = \frac{n-4}{2n-5}$. 
\begin{enumerate}
\item There exist linear maps $T_1, \dots, T_n \colon \C^{2\ell} \to \C^{\ell}$ such that
$$\mathrm{dim} \Big( \sum_{i=1}^n T_i(V)\Big) \ge 2 \cdot \mathrm{dim}(V),$$
for all non-zero subspaces $V \subseteq \C^{2\ell}$ with $\mathrm{dim}(V) < \alpha \ell$. 
\item Let $\bL$ be a complex line bundle over a compact Hausdorff space $Y$. Then there exist bundle maps $S_1, \dots, S_n \colon \bL \otimes 1_{2\ell} \to \bL \otimes 1_\ell$ satisfying
$$\mathrm{dim} \Big( \sum_{i=1}^n (S_i)_y (V)\Big) \ge 2 \cdot \mathrm{dim}(V),$$
for all $y \in Y$ and all non-zero subspaces $V \subseteq (\bL \otimes 1_{2 \ell})_y$ with $\mathrm{dim}(V) < \alpha \ell$.
\end{enumerate}
\end{corollary}

\begin{proof} (i). Inequality~\ref{eq:3.1} holds with $d_Y = 0$, $d_E = 2\ell$, $d_F=\ell$, $s= \mathrm{dim}(V)$, $t=2s$, 
if and only if $s< \alpha \ell$.

(ii). Identify $\bL \otimes 1_{2\ell}$ and $\bL \otimes 1_{\ell}$  with $\bL \otimes \C^{2\ell}$ and  $\bL \otimes \C^{\ell}$, respectively, and let $T_i \colon \C^{2\ell} \to \C^\ell$, $1 \le i \le n$, be as in (i), and set 
$$S_i:= \Id_\bL \otimes T_i \colon \bL \otimes \C^{2\ell} \to \bL \otimes \C^\ell, \qquad 1 \le i \le n.$$ 
Since $(\bL \otimes \C^\ell)_y \cong \C \otimes \C^\ell = \C^\ell$, the statement of (ii) reduces to the conclusion of (i).
\end{proof}

\noindent We mention also another corollary to Lemma~\ref{lm:3.1}, which will not be used here, but which has relevance for a problem mentioned at an IPAM lecture in 2004 by Avi Wigderson, answered in \cite{LZ:expanders}. Wigderson's question was to find \emph{explicit} examples of dimension expanders, while Lemma~\ref{lm:3.1} (and the corollary below) only show that they exist.

\begin{corollary} Let $n \ge 2$ be an integer, let $\ep >0$, and $0 < \alpha < 1$ be such that 
\begin{equation} \label{eq:dim-expansion}
n > 1 + \ep, \quad (1+\ep)\alpha < 1, \quad (n\alpha+1)(1+\ep) < \alpha(1+\ep)^2 +(n-1+\alpha).
\end{equation}
Then, for each integer $\ell \ge 1$, there exist linear maps $T_i \colon \C^\ell \to \C^\ell$, $1 \le i \le n$, such that
\begin{equation} \label{eq:dim-expansion-b}
\mathrm{dim}\Big(\sum_{i=1}^n T_i(V)\Big) \ge (1+\ep) \mathrm{dim}(V),
\end{equation}
for all subspaces $V \subseteq \C^\ell$ of dimension $\mathrm{dim}(V) < \alpha \ell$. 
\end{corollary}

\begin{proof} The stated inequalities make \eqref{eq:3.1} hold with $d_Y = 0$, $d_E = d_F = \ell$,  $\mathrm{dim}(V)= s$, for $0<s < \alpha \ell$, and $t = (1+\ep)\, \mathrm{dim}(V)$.
\end{proof}

\noindent The significance of this corollary is that the  inequalities in \eqref{eq:dim-expansion} do not depend on the dimension $\ell$. If the conclusion \eqref{eq:dim-expansion-b} holds, then clearly $n \ge 1+\ep$ and $(1+\ep)\alpha \le 1$. Also, as long as the condition $(1+\ep)\alpha < 1$ is satisfied, then  \eqref{eq:dim-expansion} has a solution for $n$ large enough.

\begin{lemma} \label{lm:sum} Let $Y$ be a compact Hausdorff space and let $E_1,E_2,F_1,F_2$ be complex vector bundles over $Y$. Let $n, s \ge 2$ and suppose there exist $T_{i,j} \in \Hom_Y(E_j,F_j)$, $j=1,2$, $1 \le i \le n$, such that
$$\mathrm{dim} \Big( \sum_{i=1}^n (T_{i,j})_y (V)\Big) \ge 2 \cdot \mathrm{dim}(V), \quad j=1,2,$$
for $y \in Y$ and all non-zero subspaces $V \subseteq (E_j)_y$ with $\mathrm{dim}(V) \le s$. Then $T_i = T_{i,1} \oplus T_{i,2} \in \Hom_Y(E_1 \oplus E_2, F_1 \oplus F_2)$, $1 \le i \le n$, satisfy
$$\mathrm{dim} \Big( \sum_{i=1}^n (T_{i})_y (V)\Big) \ge 2 \cdot \mathrm{dim}(V),$$
for all $y \in Y$ and all non-zero subspaces $V \subseteq (E_1 \oplus E_2)_y$ with $\mathrm{dim}(V) \le s$. 
\end{lemma}

\begin{proof} Let $V \subseteq (E_1 \oplus E_2)_y$ with $\mathrm{dim}(V) \le s$, and set $W = \sum_{i=1}^n T_i(V) \subseteq (F_1 \oplus F_2)_y$. Let $\pi_j \colon (E_1 \oplus E_2)_y \to (E_j)_y$ and $\rho_j \colon (F_1 \oplus F_2)_y \to (F_j)_y$  be the coordinate mappings, $j=1,2$. Set $V_1 = V \cap (E_1 \oplus 0)_y $ and $W_1 = W \cap (F_1 \oplus 0)_y$. Then $V/V_1  \cong \pi_2(V)$, $W/W_1 \cong \rho_2(W)$, 
$$\sum_{i=1}^n (T_{i,1} \oplus 0)(V_1) \subseteq W_1, \qquad \sum_{i=1}^n T_{i,2}(\pi_2(V)) = \rho_2(W),$$
$\mathrm{dim}(V_1) \le s$ and $\mathrm{dim}(\pi_2(V)) \le s$.
It follows that
$$\mathrm{dim}(W) = \mathrm{dim}(W_1) + \mathrm{dim}(\rho_2(W)) \ge 2 \,  \mathrm{dim}(V_1) + 2 \, \mathrm{dim}(\pi_2(V)) = 2 \, \mathrm{dim}(V).$$

\vspace{-.4cm}
\end{proof}

\noindent We shall now turn to the proof of Proposition~\ref{prop:A_{m,R}} in the shape of 
Proposition~\ref{prop:4.1} below. Before formally beginning the proof we shall set up some notation. For each integer $k \ge 1$ let $\CP^k$ denote the $k$-dimensional projective complex space consisting of all complex lines through zero in $\C^{k+1}$. Let $\bL_k$ denote the tautological complex line bundle over $\CP^k$ that to each point in $\CP^k$ associates the corresponding complex line. 

The cohomology ring of $\CP^k$ is $H^*(\CP^k) \cong \Z[x]/(x^{k+1})$ and $e(\bL_k) = -x$, where $e( \, \cdot \,)$ denotes the Euler class. Recall that $e(E \oplus F) = e(E) \cdot e(F)$, whenever $E$ and $F$ are vector bundles over the same manifold. Consequently, $e(\bL_k \otimes 1_r) = (-x)^r \ne 0$, for $1 \le r \le k$, where $\bL_k \otimes 1_r$ denotes the $r$-fold direct sum $\bL_k \oplus \cdots \oplus \bL_k$. Next, given integers $k_1, \dots, k_m \ge 1$, set $Y = \CP^{k_1} \times \cdots \times \CP^{k_m}$, and consider the (smooth) complex vector bundle
$$E = (\widetilde{\bL}_{k_1} \otimes 1_{r_1}) \oplus (\widetilde{\bL}_{k_2} \otimes 1_{r_2}) \oplus \cdots \oplus (\widetilde{\bL}_{k_m} \otimes 1_{r_m}),$$
over $Y = \prod_{j=1}^m \CP^{k_j}$, where $\widetilde{\bL}_{k_j} = \pi_j^*(\bL_{k_j})$ is the pullback of $\bL_{k_j}$  under the $j$th coordinate map $\pi_j \colon Y \to \CP^{k_j}$, and $r_1, \dots, r_m \ge 1$ are integers. By the  K\"unneth formula, 
(see \cite[Theorem A6]{MilSta:classes}), we get that $e(E) \ne 0$ whenever $r_j \le k_j$, for all $j$. 

It is a fundamental property of the Euler class that if $E$ is a complex vector bundle over $Y$ with non-zero Euler class, and if $F_0,F_1$ are trivial complex vector bundles over $Y$ with $\mathrm{dim}(F_0) > \mathrm{dim}(F_1)$, then $F_0 \nprecsim E \oplus F_1$. The use of the Euler class to establish perforation properties in \Cs s was pioneered by J.\ Villadsen in \cite{Vil:perforation}.

\begin{proposition} \label{prop:4.1} Let $m,R \ge 1$ be integers, set 
\begin{align*}
\alpha_{0,j} &= 40\, m \, 2^{R-j}, \quad 0 \le j \le R; \qquad \alpha_{i,j} = 280 \, m \, 2^{R+3i-j-3}, \quad 1 \le i \le j \le R,\\
d_j &= 40 \, m \, 2^{R+2j}, \hspace{.25cm}  0 \le j \le R; \qquad  k_i = m \sum_{j=i}^R \alpha_{i,j}, \hspace{1.8cm} 1 \le i\le R,
\end{align*}
and set $Y = \prod_{i=1}^R \CP^{k_i}$. Let $\widetilde{\bL}_0$ denote the trivial complex line bundle over $Y$, set $k_0=0$, and, following the notation above, define the following smooth vector bundles over $Y$:
$$E_j = \bigoplus_{i=0}^j  \, \widetilde{\bL}_{k_i} \otimes 1_{\alpha_{i,j}}, \quad 0 \le j \le R; \qquad E_{j+1} = E_j \oplus E_j, \quad j \ge R.$$
It follows that
$$E_j \precsim_{\, n, \delta} E_{j+1}, \; \; \text{for all} \; \; j \ge 0, \qquad E_0 \otimes 1_{2m} \nprecsim \bigoplus_{i=0}^R E_i \otimes 1_m,$$
when $n=8$ and $1/2 < \delta < 1$. 
\end{proposition}

\begin{proof}  All exponents of $2$ in the definitions are non-negative (for $\alpha_{i,j}$ we have
$R+3i-j-3\ge3i-3\ge0$, since $j\le R$), so all constants are positive integers. Note that
$\alpha_{0,0}=d_0 = 40 \, m \, 2^R$ and that $\alpha_{i,j}=7d_0\,2^{3i-j-3}$, for $1\le i\le j\le R$. Moreover,
\begin{equation}\label{eq:alpha}
\alpha_{i,j}=2\,\alpha_{i,j+1},\quad 0\le i\le j\le R-1;\qquad
\alpha_{j+1,j+1}=\tfrac72\,d_j,\quad 0\le j\le R-1 .
\end{equation}
We verify that $d_j=\sum_{i=0}^j\alpha_{i,j}$ for $0\le j\le R$, showing that $E_j$ has rank $d_j$.
This is clear for $j=0$. If it holds for some $0\le j\le R-1$, then by \eqref{eq:alpha},
\[
\sum_{i=0}^{j+1}\alpha_{i,j+1}=\tfrac12d_j+\tfrac72d_j=4d_j=d_{j+1}.
\]

We verify the last claim of the proposition using the Euler class obstruction explained above. To this end, write
$$\bigoplus_{i=0}^R E_i \otimes 1_m = \bigoplus_{i=0}^R \widetilde{\bL}_{k_i} \otimes 1_{\beta_i},$$
where $$\beta_0=m\sum_{j=0}^R\alpha_{0,j}=40m^2(2^{R+1}-1), \qquad
\beta_i=m\sum_{j=i}^R\alpha_{i,j}=k_i, \quad 1\le i\le R.$$
The Euler class of the bundle $\bigoplus_{i=1}^R \widetilde{\bL}_{k_i} \otimes 1_{\beta_i}$ is therefore non-zero by the comments above the proposition. Now, $E_0 \otimes 1_{2m}$ is the trivial bundle of rank $2md_0$, and $\bigoplus_{i=0}^R (E_i \otimes 1_m)$ is the sum of a trivial bundle of rank $\beta_0$ and a bundle with non-trivial Euler class. As $2md_0 > \beta_0$, we conclude that 
$E_0 \otimes 1_{2m} \nprecsim \bigoplus_{i=0}^R \, E_i \otimes 1_m$.

Let $n=8$ and $1/2 < \delta <1$. We shall now show that $E_j \precsim_{\,n, \delta} E_{j+1}$, for all $j \ge 0$. This is easy, and contained in 
Lemma~\ref{lm:n-delta-precsim}~(ii), for $j \ge R$. 

Let $0 \le j \le R-1$. We show that $E_j \precsim_{\,n, \delta} E_{j+1}$ in two steps via Lemma~\ref{lm:3.2}. In Step 1 we use Corollary~\ref{cor:C^n} to find bundle maps $T_i \colon E_j \to E_{j+1}$, $1 \le i \le 5$, satisfying the conditions \eqref{eq:3.2} of Lemma~\ref{lm:3.2} for subspaces $V \subseteq (E_j)_y$ of dimension $\le 7m$. In Step 2 we use Lemma~\ref{lm:3.1} to find bundle maps $T_6, T_7, T_8 \colon E_j \to E_{j+1}$ satisfying \eqref{eq:3.2} for subspaces $V \subseteq (E_j)_y$ of dimension between $7m$ and $d_j$.

Recall that $\alpha_{i,j} = 2 \, \alpha_{i,j+1}$, for $0 \le i \le j$. We can therefore write
$$E_j = \bigoplus_{i=0}^j  \, \widetilde{\bL}_{k_i} \otimes 1_{2\alpha_{i,j+1}}, \quad 
E_{j+1} = \Big(\bigoplus_{i=0}^j  \, \widetilde{\bL}_{k_i} \otimes 1_{\alpha_{i,j+1}}\Big) \oplus 
\big(\widetilde{\bL}_{k_{j+1}} \otimes 1_{\alpha_{j+1,j+1}}\big).$$
Write $E_{j+1} = E_{j+1}^{\, \mathrm{old}} \oplus E_{j+1}^{\, \mathrm{new}}$ according to the decomposition above, and observe that
$$\ell_0 := \min\{\alpha_{i,j+1} : 0 \le i \le j\} = \alpha_{0,j+1} = 40 \, m\,2^{R-j-1}\ge 40 \, m.$$
It follows from Corollary~\ref{cor:C^n}, with $n=5$ and $\alpha = 1/5$, and (repeated use of) Lemma~\ref{lm:sum} that we can find bundle maps 
$T_i \colon E_j \to E_{j+1}^{\, \mathrm{old}}$, $1 \le i \le 5$, such that
\begin{equation} \label{eq:1-7}
\mathrm{dim} \big( \sum_{i=1}^5 (T_i)_y(V)\big) \ge 2 \cdot \mathrm{dim}(V),
\end{equation}
for all $y \in Y$ and all non-zero subspaces $V \subseteq (E_j)_y$ with $\mathrm{dim}(V) \le 
 7 m < \alpha \ell_0$.  Composing $T_i$ with the inclusion  map $ E_{j+1}^{\, \mathrm{old}} \to E_{j+1}$ we may think of each $T_i$, $1\le i \le 5$,  as a bundle map $E_j \to E_{j+1}$. This completes Step 1.

We next find bundle maps $T_6, T_7, T_8 \colon E_j \to E_{j+1}^{\, \mathrm{new}}$ satisfying 
 \begin{equation} \label{eq:8-10}
\mathrm{dim} \big( \sum_{i=6}^{8} (T_i)_y(V)\big) \ge 2 \cdot \mathrm{dim}(V),
\end{equation}
for all $y \in Y$ and all non-zero subspaces $V \subseteq (E_j)_y$ with $7m \le \mathrm{dim}(V) \le d_j$. 

The rank of $E_j$ is $d_j$, and the rank of $E_{j+1}^{\, \mathrm{new}}$ is $\alpha_{j+1,j+1} = \frac{7}{2} \cdot d_j$. The vector bundles $E_j$ and $E_{j+1}^{\, \mathrm{new}}$ only refer to the space $Y_{j+1} = \prod_{i=1}^{j+1} \CP^{k_i}$, which has dimension 
$$d = \sum_{i=1}^{j+1} k_i =m \sum_{i=1}^{j+1} \sum_{\ell=i}^R \alpha_{i,\ell} = 7 m d_0 \sum_{i=1}^{j+1} \sum_{\ell=i}^R 2^{3i-\ell-3} 
<7md_0\sum_{i=1}^{j+1}4^{i-1}<\tfrac73md_0\,4^{j+1}=\tfrac{28}3md_j,$$
With $\mathrm{dim}(V)=s$, $t = 2s$, and $n=3$ in \eqref{eq:3.1}, and imposing the condition $7m \le s \le d_j$, we get
\[
(3s-2s)\big(\tfrac72d_j-2s\big)-s(d_j-s)=\tfrac52sd_j-s^2\ge\tfrac32sd_j\ge\tfrac{21}2md_j
>\tfrac{28}3md_j>d .
\]
Lemma~\ref{lm:3.1} therefore gives the existence of the bundle maps $T_6, T_7, T_{8} \colon E_j \to E_{j+1}^{\, \mathrm{new}}$  satisfying \eqref{eq:8-10}.  As above, composing $T_i$ with the inclusion  map $ E_{j+1}^{\, \mathrm{new}} \to E_{j+1}$ we may think of each $T_i$, $6 \le i \le 8$, as a bundle map $E_j \to E_{j+1}$. 

The combined bundle maps $T_i \colon E_j \to E_{j+1}$, $1 \le i \le 8$, satisfy the conditions of Lemma~\ref{lm:3.2}, with $n=8$, $1/2 < \delta < 1$, so we  conclude that $E_j \precsim_{\, n,\delta} E_{j+1}$, as desired.
\end{proof}

\noindent Proposition~\ref{prop:4.1} above clearly implies Proposition~\ref{prop:A_{m,R}}, and hence the proof of Theorem~\ref{thm:main2} is complete.

\section{Applications} \label{sec:applications}

\noindent We state here some consequences of the existence of quasitraces that are not traces. Let us first reiterate the statement of Theorem~\ref{thm:main2}, answering Question~\ref{QuasiQues} in the negative:

\begin{corollary} \label{cor:main2a} There exists a quasitrace on a unital \Cs{} $\cA$ which is not a trace.
\end{corollary}

\begin{proof} Take $\cA = \cB(n,\delta)$, with $n = 8$ and $1/2 < \delta <1$, cf.\ Theorem~\ref{thm:main2}.
\end{proof}

\noindent It was noted in Section~\ref{subsec:AW} that Question~\ref{QuasiQues} is equivalent to Question~\ref{AWQuestion}, which hence also has a negative answer:

\begin{corollary} \label{cor:AW} There exists a type II$_1$ $AW^*$-factor which is not a $W^*$-algebra.
\end{corollary}

\begin{proof} Arguing as in Section~\ref{subsec:AW}, take $\cA= \cB(n,\delta)$, with $n=8$ and $1/2<\delta< 1$, so that $\cA$ is a traceless \Cs{} with a quasitrace. Choose an extremal quasitrace on $\cA$. Follow the recipe described above Question~\ref{QuasiQues} to construct a type II$_1$ $AW^*$-factor $\cM$ that contains a quotient of $\cA$.  In particular, $\cM$ contains elements (a $(n,\delta)$-hyponormal
set) $\{x_1,\dots,x_{n}\}$,  satisfying condition \eqref{eq:UH}. Hence $\cM$ has no tracial state, so it is not a $W^*$-algebra.
\end{proof}

\noindent
Note that we (and OpenAI) do not exhibit a nonlinear quasitrace or a wild II$_1$
$AW^*$-factor.  One could in principle construct a nonlinear quasitrace, but the Cuntz
semigroup of $\cB(n,\delta)$ would have to be explicitly described, a daunting
task.  Exhibiting a wild II$_1$ $AW^*$-factor is even more daunting, since in addition
an ultraproduct construction must be used.

Take a type II$_1$ $AW^*$-factor $\cM$ as in the proof of Corollary~\ref{cor:AW} above. This $\cM$ is highly nonseparable and cannot even be
represented on a separable Hilbert space \cite{Wright76}.  But it does contain a $(n,\delta)$-hyponormal
set $\{x_1,\dots,x_{n}\}$, for $n =8$ and $1/2 < \delta < 1$, which generates a separable sub-\Cs{} $\cA_0$ of $\cM$. Using the notion of SI, \emph{separably inheritable},  described in \cite[II.8.5]{BlackadarOperator}, we show:

\begin{proposition} \label{prop:sep-ex}
Let $\cM$ be a traceless type II$_1$ $AW^*$-factor as above. 
There is a sub-\Cs{} $\cA$ of $M$ with the following properties:
\begin{enumerate}
\item  $\cA$ is separable, simple, unital and stably finite. 
\item  $\cA$ contains an $(n,\delta)$-hyponormal set $\{x_1,\dots,x_{n}\}$, for $n =8 $ and $1/2 <\delta < 1$, and hence has no tracial state. 
\item  $\cA$ has a unique normalized quasitrace, the restriction of the quasitrace $\tau$ of $\cM$.
\item  $\cA$ has real rank 0 and stable rank 1.
\item  $K_0(\cA)$ is order-isomorphic to an additive subgroup of $\R$.
\item  If $p,q$ are projections in $M_k(\cA)$ for some $k$, then $p\sbo q$ in $M_k(\cA)$ if and only if $\tau_k(p)\leq\tau_k(q)$, where $\tau_k$ is the unique extension of $\tau$ to $M_k(\cM)$.
\end{enumerate}
\end{proposition}

\begin{proof}
It suffices to note that the properties in (i), (iv), and (vi) are SI properties, for then if $\cA$ 
satisfies them and contains $\cA_0$, thus contains an $(n,\delta)$-hyponormal set, then (v) and (iii) will follow automatically.  Properties (i) and (iv) are discussed
in \cite[II.8.5]{BlackadarOperator}.  

For (vi), let $\cD$ be a \Cs{} with a quasitrace $\tau$
satisfying (vi) for projections in $M_n(\cD)$ for all $n$, and let $\cB$ be a separable sub-\Cs.
Define an increasing sequence $\{\cC_n\}$ of sub-\Cs s of $\cD$ as follows.  Let $\cC_1=\cB$.
If $\cC_n$ has been defined, let $\cP$ be a set consisting of one projection in each
equivalence class of projections in $M_k(\cC_n)$ for each $k$.  
Then $\cP$ is countable.  For each $p,q\in \cP$ with
$\tau_k(p)\leq\tau_k(q)$, let $u_{p,q}$ be a partial isometry in $M_k(\cD)$ with $u^*u=p$ and
$uu^*\leq q$.  Let $\cS$ be the set of all elements of $\cD$ which are matrix entries of a $u_{p,q}$;
then $\cS$ is countable.  Let $\cC_{n+1}$ be the sub-\Cs{} of $\cD$ generated by $\cC_n$ and $\cS$.
Then $\cC_{n+1}$ is separable, and if $p,q$ are projections in $M_k(\cC_n)$ for some $k$
with $\tau_k(p)\leq\tau_k(q)$, then $p\sbo q$ in $M_k(\cC_{n+1})$.  If $\cC=\overline{\bigcup_n \cC_n}$,
then $\cC$ is separable and has the property in (vi) for the quasitrace $\tau$.
It is also clear that the property is preserved under (unital) inductive limits.
\end{proof} 

\noindent Filling in the missing case in Kirchberg's Theorem~\ref{thm:Kir-simple}, we have:

\begin{corollary} \label{cor:A-B} There exist separable unital simple stably finite \Cs s $\cA$ and $\cB$ such that their minimal tensor product $\cA \otimes \cB$ is purely infinite.
\end{corollary}

\begin{proof} Take $\cA$ as in Proposition~\ref{prop:sep-ex} above and $\cB = C^*_\lambda(\mathbb{F}_\infty)$. It then follows from Theorem~\ref{thm:HP} that $\cA \otimes \cB$ is properly infinite. Tensoring $\cA$ or $\cB$ with a UHF-algebra, they are still stably finite and simple, and now their tensor product is purely infinite by Theorem~\ref{thm:Kir-simple}.
\end{proof}

\noindent Theorem~\ref{thm:Kir-simple} and Corollary~\ref{cor:A-B} leave open several questions about the finiteness properties of the tensor product of two unital simple stably finite \Cs s $\cA$ and $\cB$. As mentioned below Theorem~\ref{thm:Kir-simple}, if $\cA$ and $\cB$ both admit a tracial state, e.g.,  if both are exact, then $\cA \otimes \cB$ has a tracial state and is stably finite. Also, $\cA \otimes \cB$ is stably finite if one of $\cA$ and $\cB$ is quasidiagonal. Conversely, if $\cA$ has a unital sub-\Cs{} isomorphic to $C^*_\lambda(\mathbb{F}_\infty)$ and if $\cB$ does not have a tracial state, then we see from Theorem~\ref{thm:HP} that $\cA \otimes \cB$ is properly infinite. 

A simple unital \Cs{} $\cD$ is said to be \emph{tensorially prime} if it is not (isomorphic to) the tensor product of two (necessarily unital and simple) infinite dimensional \Cs s. It is an immediate consequence of Kirchberg's Theorem~\ref{thm:Kir-simple} and Haagerup's Theorem~\ref{HaagerupExact} that if $\cD$ is a \emph{non-tensorially prime} unital simple exact \Cs, then $\cD$ is either stably finite or purely infinite (and in the former case, $\cD$ has a tracial state). We know that not all unital simple \Cs s fall into this dichotomy, as shown in \cite{Ror:simple}, that provides an example of a (necessarily tensorially prime) unital simple separable nuclear \Cs, that is neither stably finite nor purely infinite.
These observations leave open the following questions:

\begin{question} Let $\cA$ and $\cB$ be unital simple infinite-dimensional stably finite \Cs s.
\begin{enumerate}
\item Does it follow that $\cA \otimes \cB$ is stably finite, if one of $\cA$ and $\cB$ is nuclear?
\item Must $\cA \otimes \cB$ be either stably finite or purely infinite? 
\item Is there a (natural) class of simple unital \Cs s $\cA$ for which $\cA \otimes \cB$ is properly infinite (or purely infinite) for every unital simple \Cs{} $\cB$ that admits no quasitrace? 

(As remarked above, any \Cs{} $\cA$ that contains $C^*_\lambda(\mathbb{F}_\infty)$ has this property.)
\item Can one, for each integer $n \ge 2$, find a  unital simple infinite-dimensional stably finite \Cs{} $\cA$ such that its $(n-1)$th tensor power $\cA^{ \otimes (n-1)}$ is stably finite while $\cA^{\otimes n}$ is not stably finite. (By Kirchberg's theorem, if $\cA^{\otimes n}$ is not stably finite, then $\cA^{\otimes (n+1)}$ is purely infinite.)
\end{enumerate}
\end{question}

\noindent The last question is rather speculative, and is included to illustrate that the existence of such \Cs s cannot be ruled out with our current knowledge.

Going back to  $AW^*$-algebras, Corollary~\ref{cor:AW} leaves open the following:
 
\begin{question}
What about II$_\infty$ $AW^*$-factors?  If $\cM$ is a II$_\infty$ AW*-factor, then
$\cM$ has corners which are II$_1$ $AW^*$-factors.  These corners are presumably wild
if $\cM$ is wild, but this is not obvious.  There is no known tensor-product-type
decomposition of a II$_\infty$ $AW^*$-factor as a II$_1$ tensor a I$_\infty$ (there may
be some $\sigma$-completion, AW*-module, or ultraproduct construction which yields this).
\begin{enumerate}
    \item  If $\cM$ is a wild Type II$_\infty$ $AW^*$-factor and $\cN$ a II$_1$ corner,
    is $\cN$ wild?
    \item  If $\cN$ is a II$_1$ $AW^*$-factor, is there a II$_\infty$ $AW^*$-factor $\cM$
    with a corner isomorphic to $\cN$?  (A $\sigma$-completion of $\cN\otimes\cK$,
    or its multiplier algebra, might work.)
    \item  Is there even any wild II$_\infty$ $AW^*$-factor?
\end{enumerate}
A positive answer to (ii) would yield a simple proof that a matrix algebra over a II$_1$
$AW^*$-factor is a (II$_1$) $AW^*$-factor.  The transition from II$_1$ to II$_\infty$ is
subtle even in the $W^*$-case: for example, recall how hard it was to prove uniqueness
of the hyperfinite II$_\infty$ factor.
\end{question}

\begin{question}
There is presumably a huge supply of wild II$_1$ $AW^*$-factors with varying properties.
For example: Is there a wild \emph{injective} II$_1$ $AW^*$-factor?

\medskip \noindent
Recall that an injective \Cs{} is necessarily an $AW^*$-algebra but not necessarily a $W^*$-algebra, \cite[IV.2.1.7-IV.2.1.8]{BlackadarOperator}. 
\end{question}

\section{Hyponormality} \label{sec:hyponormal}

\noindent
Since it is now known that there exist stably finite \Cs s without traces, Proposition~\ref{prop:sep-ex}, 
and wild type II$_1$
$AW^*$-factors, Corollary~\ref{cor:AW}, there are interesting questions about existence of hyponormal  elements and sets in
such algebras, cf.\ Definition~\ref{def:n-delta-comp}.

\newpage

\begin{question} \mbox{}
\begin{enumerate}
\item[(i)] For which $n \ge 1$ is there a stably finite $n$-hyponormal \Cs?
\item[(i$'$)] For which $n\ge 1$ is there an $n$-hyponormal II$_1$ $AW^*$-factor?
\item[(ii)] For which $n\ge 1$ and $\frac{1}{n} \le \delta<1$ is there a stably finite $(n,\delta)$-hyponormal \Cs?
\item[(ii$'$)] For which $n \ge 1$ and $\frac{1}{n} \le \delta<1$ is there an $(n,\delta)$-hyponormal type II$_1$ $AW^*$-factor?
\end{enumerate}
\end{question}

\noindent
Questions (ii) and (ii$'$) have the same answer by \cite{BlaHan:quasitrace}, 
since the image of an $(n,\delta)$-hyponormal set 
in a quotient is again $(n,\delta)$-hyponormal, but (i) and (i$'$) do not obviously have the same 
answer, or the same answer as (ii).  (Of course, an $(n,\delta)$-hyponormal set for some $\delta$
is $n$-hyponormal, but $n$-hyponormal sets are much more general.)

By Corollary~\ref{cor:AW} (and its proof), there is a type II$_1$ $AW^*$-factor which is $(n,\delta)$-hyponormal with $n=8$ and $1/2 < \delta < 1$.

We can define the {\em hyponormality}, $\mathrm{hyp}(\cA)$, of a  \Cs{}  $\cA$ to be the smallest $n$ for which
$\cA$ is $n$-hyponormal ($\infty$ if there is no such $n$), and the {\em $\delta$-hyponormality},
$\delta$-$\mathrm{hyp}(\cA)$, of $\cA$ to be the smallest $n$ for which there is 
$1/n \le \delta<1$, such that $\cA$ is 
$(n,\delta)$-hyponormal (one could also fix $\delta$ to get additional invariants).
Then $\mathrm{hyp}(\cA)\leq \delta$-$\mathrm{hyp}(\cA)$ for all \Cs s $\cA$, and by Theorem~\ref{thm:HP}, $\delta$-$\mathrm{hyp}(\cA) <\infty$ if and only if $\cA$ has no trace.

\begin{question}
Which values of $n$ occur for the hyponormality or $\delta$-hyponormality of stably finite \Cs s
or II$_1$ $AW^*$-factors?
\end{question}

\noindent
The only obvious restriction is that $\delta$-$\mathrm{hyp}(\cA)>1$ for every $\cA$.
In fact, $\delta$-$\mathrm{hyp}(\cA)=2$ if $\cA$ is properly infinite.
But we can do better in the finite case.  We summarize below some results on which $(n,\delta)$ satisfy the equivalent conditions of Proposition~\ref{prop:QT-B(n,d)}.

\begin{proposition} \label{prop:x} In the following $n, n' \ge 2$  are integers, $1/n \le \delta < 1$, and $1/n' \le \delta' < 1$.
\begin{enumerate}
\item Suppose that $B(n,\delta)$ admits a quasitrace. Then $B(n',\delta')$ admits a quasitrace for all $n' \ge n$ and all $\delta' \ge \delta$.
\item If $B(n,\delta)$ admits a quasitrace, then so does $B(n^k,\delta^k)$, for all $k \ge 1$.
\item $B(n,1/n) = \cO_n$ which is properly infinite, and hence does not admit a quasitrace.
\item $B(2,\delta)$ is properly infinite, for all $1/2 \le \delta < 1$, and hence does not admit a quasitrace.
\end{enumerate}
\end{proposition}

\begin{proof} (i). This follows from Proposition~\ref{prop:QT-B(n,d)}, since any $(n,\delta)$-hyponormal set is also a $(n',\delta')$-hyponormal set when $n' \ge n$ and $\delta' \ge \delta$. (Add $n'-n$ zeros to the given $(n,\delta)$-hyponormal set to make it a $(n',\delta')$-hyponormal set.)

(ii). If $x_1, \dots, x_n$ is a $(n,\delta)$-hyponormal set, then $\{x_{i_1} \cdots x_{i_k} : 1  \le i_j \le n, 1 \le j \le k\}$ is an $(n^k,\delta^k)$-hyponormal set.

(iii). Let $x_1, \dots, x_n$ be a $(n,1/n)$-hyponormal set, and set $s_i= \sqrt{n} \, x_i$, for $1 \le i \le n$. Then 
$\sum_{i=1}^n s^*_is_i = n \cdot 1$ and $\sum_{i=1}^n s_is_i^* \le 1$. The inequality shows that $\|s_i\| \le 1$ and the equality then implies that $s_i^*s_i = 1$, for all $i$. 

(iv). By Lemma~\ref{lm:propinf} it suffices to show that no unital finite \Cs{} $\cA$ can contain a $(2,\delta)$-hyponormal set.  Suppose to reach a contradiction that $x_1,x_2$ is a $(2,\delta)$-hyponormal set. Then $\|x_i\|^2=\|x_ix_i^*\| \le \delta$, and as $1 = x_1^*x_1+x_2^*x_2$, we see that $(1-\delta) \cdot 1 \le x_i^*x_i \le \delta \cdot 1$, for $i=1,2$. This implies that $x_1^*x_1$ and $x_2^*x_2$ are invertible, and since $\cA$ is assumed to be finite, it follows that $x_1$ and $x_2$ are invertible. Let $x_i = u_i |x_i|$ be the polar decompositions for $x_i$, where $u_i = x_i |x_i|^{-1}$ is a unitary, for $i=1,2$.
Set $w = u_1^*u_2$, which also is a unitary. Put $a = x_1^*x_1$ so that $x_2^*x_2 = 1-a$. Conjugating the inequality
$u_1 a u_1^* + u_2(1-a)u_2^* = x_1x_1^* + x_2x_2^* \le \delta \cdot 1$ by $u_1^*$, we get $a + 1 -waw^* \le \delta \cdot 1$, so that 
$a+ (1-\delta)1 \le waw^*$. Conjugating this inequality by $w$ yields 
$$a+ 2(1-\delta)1 \le waw^* + (1-\delta)1 \le w^2 a (w^*)^2.$$
Further iteration yields $a + k(1-\delta)1 \le w^ka(w^*)^k$, for all $k \ge 1$, which is impossible.
\end{proof}

\noindent
It follows from (iv) that $\delta$-$\mathrm{hyp}(\cA)\geq3$ for every $\cA$ which is not properly infinite.

\begin{question} The results mentioned above leave open the following questions:
\begin{enumerate}
    \item What is the smallest value of $n$ for which $B(n,\delta)$ has a quasitrace, for some $1/n < \delta <1$? 
    
    Denote the smallest $n$ by $n_0$. From Theorem~\ref{thm:main2} and Proposition~\ref{prop:x} we know that $3 \le n_0 \le 8$. It seems plausible that the answer could be $n_0=3$. 
    \item For each $n\ge n_0$, what is the smallest $\delta_n \ge 1/n$ for which $B(n,\delta)$ has a quasitrace for all $\delta \in (\delta_n,1)$? 
    
    By Proposition~\ref{prop:x} above we know that $\lim_{n\to\infty} \delta_n = 0$.
\end{enumerate}
    
\end{question}

\noindent
If $\cA$ is not finite, then $\mathrm{hyp}(\cA)=1$.  It is not known if a type  II$_1$
$AW^*$-factor can have hyponormality 1, i.e., can contain a hyponormal element.  A stably finite \Cs, e.g., the unital cone over $\mathcal{O}_2$, can contain a hyponormal element.  Even an AF-algebra can contain a hyponormal element \cite[8.3.5]{BrownO}.  But it is unknown if a 
stably finite simple \Cs{} can contain a hyponormal element.

\begin{question}
Given $k \ge 2$, how do $\mathrm{hyp}(M_k(\cA))$, respectively,  $\delta$-$\mathrm{hyp}(M_n(\cA))$, relate to $\mathrm{hyp}(\cA)$, respectively,
$\delta$-$\mathrm{hyp}(\cA)$?
\end{question}

\bibliographystyle{amsplain}


\providecommand{\bysame}{\leavevmode\hbox to3em{\hrulefill}\thinspace}
\providecommand{\MR}{\relax\ifhmode\unskip\space\fi MR }
\providecommand{\MRhref}[2]{%
  \href{http://www.ams.org/mathscinet-getitem?mr=#1}{#2}
}
\providecommand{\href}[2]{#2}

\vspace{1cm}

\noindent
Bruce Blackadar \\Department of Mathematics and Statistics \\ University of Nevada, Reno 89557 \\ Email: bruceb@unr.edu \\ https://www.bruceblackadar.com

\vspace{.6cm}

\noindent
Mikael R\o rdam \\
Department of Mathematical Sciences \\
University of Copenhagen \\ 
Universitetsparken 5, DK-2100, Copenhagen \O \\
Denmark \\
Email: rordam@math.ku.dk\\
WWW: http://web.math.ku.dk/$\sim$rordam/

\end{document}